\documentclass[12pt,letterpaper]{article}

\usepackage[T1]{fontenc}
\usepackage{lmodern}
\usepackage{mathtools,amssymb,amsthm}
\usepackage{microtype}
\usepackage[letterpaper,hmargin=1in,top=1.1in,bottom=1.1in,
            footskip=30pt]{geometry}
\usepackage{xcolor}
\ifdefined\pdfglyphtounicode
  \pdfglyphtounicode{parenleftbig}{0028}
  \pdfglyphtounicode{parenrightbig}{0029}
  \pdfglyphtounicode{parenleftBig}{0028}
  \pdfglyphtounicode{parenrightBig}{0029}
  \pdfglyphtounicode{parenleftbigg}{0028}
  \pdfglyphtounicode{parenrightbigg}{0029}
  \pdfglyphtounicode{bracketleftbig}{005B}
  \pdfglyphtounicode{bracketrightbig}{005D}
  \pdfglyphtounicode{bracketleftBig}{005B}
  \pdfglyphtounicode{bracketrightBig}{005D}
  \pdfglyphtounicode{bracketleftbigg}{005B}
  \pdfglyphtounicode{bracketrightbigg}{005D}
  \pdfglyphtounicode{braceleftbigg}{007B}
  \pdfglyphtounicode{bracerightbigg}{007D}
  \pdfglyphtounicode{bracelefttp}{23A7}
  \pdfglyphtounicode{braceleftmid}{23A8}
  \pdfglyphtounicode{braceleftbt}{23A9}
  \pdfglyphtounicode{braceex}{23AA}
  \pdfglyphtounicode{vextendsingle}{007C}
  \pdfglyphtounicode{vextenddouble}{2016}
\fi
\usepackage[unicode,pdfusetitle,bookmarksnumbered,colorlinks=true,linkcolor=blue,
            citecolor=blue,urlcolor=blue]{hyperref}
\usepackage{bookmark}
\bookmarksetup{depth=2}
\hypersetup{
  pdfauthor={Jie Fan, Xiangdi Huang, Muxi Lei},
  pdfsubject={The Cauchy problem with far-field vacuum},
  pdfkeywords={Compressible Navier-Stokes equations, Bresch-Desjardins entropy, spherical symmetry, density-dependent viscosity}
}

\numberwithin{equation}{section}
\newtheorem{theorem}{Theorem}[section]
\newtheorem{proposition}{Proposition}[section]
\newtheorem{lemma}{Lemma}[section]
\theoremstyle{definition}
\newtheorem{definition}{Definition}[section]
\newtheorem{remark}{Remark}[section]

\newcommand{\R}{\mathbb{R}}
\newcommand{\RR}{\mathbb{R}^3}
\newcommand{\dd}{\,\mathrm{d}}
\newcommand{\bu}{\mathbf{u}}
\newcommand{\bv}{\mathbf{v}}
\newcommand{\bw}{\mathbf{w}}
\newcommand{\mass}{\mathfrak{m}}
\newcommand{\cQ}{\mathcal{Q}}
\newcommand{\cD}{\mathcal{D}}
\newcommand{\cE}{\mathcal{E}}
\newcommand{\eps}{\varepsilon}
\DeclareMathOperator{\divg}{div}
\newcommand{\step}[1]{\par\smallskip\noindent\textit{Step #1.}\enspace}
\newcommand{\doi}[2]{\href{https://doi.org/#1}{#2}}
\newcommand{\preprint}[1]{\href{https://arxiv.org/abs/#1}{\mbox{arXiv:\nolinkurl{#1}}}}

\allowdisplaybreaks[1]
\title{%
  Global regularity for 3D compressible Navier--Stokes equations with arbitrarily large radial data: removing the upper bound on the BD viscosity exponent%
}
\author{%
Jie F{\small an}$^{a}$,
Xiangdi H{\small uang}$^{b}$\thanks{%
Email addresses: \href{mailto:fj0828@outlook.com}{fj0828@outlook.com} (J.~Fan);
\href{mailto:xdhuang@amss.ac.cn}{xdhuang@amss.ac.cn} (X.~D.~Huang);\newline
\hspace*{1.8em}\href{mailto:muxilei@amss.ac.cn}{muxilei@amss.ac.cn} (M.~X.~Lei).},
Muxi L{\small ei}$^{b}$\\[3pt]
{\normalsize a. College of Science, Minzu University of China, Beijing 100081, P. R. China;}\\
{\normalsize b. Institute of Mathematics, Academy of Mathematics and Systems Sciences,}\\
{\normalsize Chinese Academy of Sciences, Beijing 100190, China.}%
}
\date{}

\makeatletter
\renewcommand{\@maketitle}{%
  \begingroup
    \centering
    {\LARGE \@title\par}
    \vskip 0.8em
    {\large\lineskip .4em
      \begin{tabular}[t]{@{}c@{}}\@author\end{tabular}\par}
  \endgroup
  \vskip 0.9em}
\makeatother
\renewenvironment{abstract}
  {\par\small\centerline{\bfseries\abstractname}\smallskip
   \setlength{\abovedisplayskip}{6pt plus 1pt minus 1pt}%
   \setlength{\belowdisplayskip}{6pt plus 1pt minus 1pt}%
   \setlength{\parindent}{2em}%
   \indent\ignorespaces}
  {\par}

\begin{document}
\maketitle

\begin{abstract}
We completely resolve the problem of global existence of strong solutions with arbitrarily large radially symmetric initial data for the three-dimensional compressible Navier--Stokes equations with power-law viscosity coefficients satisfying the Bresch--Desjardins (BD) entropy relation throughout the entire
physically admissible range of viscosity exponents.

More precisely, for viscosity coefficients
\[
    \mu(\rho)=\rho^\alpha, \qquad
    \lambda(\rho)=(\alpha-1)\rho^\alpha,
\]
we establish global well-posedness for every $\alpha>2$, thereby removing the upper bound on the viscosity exponent in the supercritical regime. Combined with a series of our previous work covering $\frac{2}{3}<\alpha\le 1$[Huang-Meng, https://arxiv.org/abs/2612.21301], $1<\alpha< 11.7$[Huang-Li, https://arxiv.org/abs/2610.32062, https://arxiv.org/abs/2609.11304], our results together establishes global regularity for arbitrarily large radially symmetric initial data throughout the optimal range $\alpha\in(\frac{2}{3},\infty)$, with no restrictions on the viscosity exponent beyond the physical constraints.


\end{abstract}

% Keep the contents with the abstract. Limit the compact style to this list.
\begingroup
\makeatletter
\renewcommand*{\section}{\@startsection{section}{1}{0pt}%
  {10pt}{4pt}{\centering\normalfont\small\bfseries}}
\renewcommand*{\l@section}[2]{%
  \addvspace{2pt}%
  \@dottedtocline{1}{0em}{1.5em}{\bfseries #1}{\bfseries #2}}
\makeatother
\fontsize{10}{11.2}\selectfont
\tableofcontents
\endgroup
\clearpage

\section{Introduction}\label{sec:introduction}

\subsection{The problem and related work}\label{subsec:background}

The motion of an isentropic compressible fluid in $\RR$ is governed
by the Navier--Stokes equations
\begin{equation}\label{eq:cauchy}
 \begin{cases}
  \rho_t+\divg(\rho\bu)=0,\\
  \rho(\bu_t+\bu\cdot\nabla\bu)+\nabla p(\rho)
    =\divg(\mu(\rho)D\bu)+\nabla(\lambda(\rho)\divg\bu).
 \end{cases}
\end{equation}
Here $\rho$ and $\bu$ denote the density and velocity, respectively,
and $D\bu=(\nabla\bu+(\nabla\bu)^{\mathsf T})/2$ is the deformation
tensor. We take
\begin{equation}\label{eq:bd-law}
 p(\rho)=\rho^\gamma,\qquad \mu(\rho)=\rho^\alpha,\qquad
 \lambda(\rho)=\rho\mu'(\rho)-\mu(\rho)=(\alpha-1)\rho^\alpha .
\end{equation}
The initial data and the far-field condition are prescribed by
\begin{equation}\label{eq:data}
 (\rho,\bu)|_{t=0}=(\rho_0,\bu_0),\qquad
 \lim_{|x|\to\infty}(\rho,\bu)(t,x)=(0,0).
\end{equation}

For spherically symmetric flows of finite mass, we write
\[
 r=|x|,\qquad \rho(t,x)=\rho(t,r),\qquad
 \bu(t,x)=u(t,r)\frac{x}{r}\quad (r>0).
\]
Thus $u(t,0)=0$. The initial density is positive at each finite
point. No smallness, monotonicity or prescribed rate of decay
at infinity is assumed.

We now briefly review the related literature. For the compressible Navier--Stokes equations with constant
viscosities, Matsumura--Nishida~\cite{MN} established the global
existence of smooth solutions for small perturbations of a
constant state with positive density. For the three-dimensional
isentropic Cauchy problem, Huang--Li--Xin~\cite{HLX} obtained
global classical solutions for small initial energy, allowing
large oscillations and vacuum in the initial density. For full Navier-Stokes equations, Xin~\cite{Xin98}
proved that smooth solutions in inhomogeneous Sobolev
spaces must blow up in finite time if the initial density is
nontrivial and compactly supported. Furthermore, under additional conditions
on the initial data near the vacuum boundary,
Li--Wang--Xin~\cite{LWX} ruled out local existence of
classical solutions in inhomogeneous Sobolev
spaces for any positive time $T>0$. 

For large data, Lions~\cite{Lions} proved the global existence
of finite-energy weak solutions in three dimensions for
$\gamma\ge9/5$. Feireisl--Novotn\'y--Petzeltov\'a~\cite{FNP}
extended this result to $\gamma>3/2$. Under spherical symmetry,
Jiang--Zhang~\cite{JZ} obtained global weak solutions for every
$\gamma>1$. As for smooth radial solutions in a ball,
Huang--Matsumura~\cite{HMat} showed that finite-time breakdown
requires either concentration or vanishing of the density near
the center. For certain pressure laws,
Merle--Rapha\"el--Rodnianski--Szeftel~\cite{MRRS} constructed
smooth radial data in $\mathbb R^3$ for which the density blows
up at the origin in finite time.

For constant shear viscosity $\mu>0$ and bulk viscosity
$\lambda(\rho)=\rho^\beta$, Vaigant--Kazhikhov~\cite{VK}
established the global existence of strong solutions in two
dimensions for $\beta>3$ and large initial data with density
bounded away from zero. Under the same restriction on $\beta$,
Jiu--Wang--Xin~\cite{JWXp} obtained global classical solutions
on $\mathbb T^2$ allowing initial vacuum. They also established
global well-posedness for the Cauchy problem with vacuum at
infinity in weighted Sobolev spaces~\cite{JWXc}.
Huang--Li~\cite{HJLp,HJLc} relaxed the condition on
$\beta$ to $\beta>4/3$ for both the periodic problem and the
Cauchy problem with vacuum at infinity. For positive far-field
density, Jiu--Wang--Xin~\cite{JWXpos} obtained global classical
solutions for $\beta>4/3$ under suitable weighted assumptions
on the initial data. More recently, Fan--Jiang--Li--L\"u~\cite{FJLL}
extended the results of Huang--Li to $\beta>1$.
At the endpoint $\beta=1$, Fan--Huang--Lei~\cite{FHLbulk}
proved global strong solvability on $\mathbb T^2$, and
Li--Liang--Ye~\cite{LLY} obtained the corresponding result
in $\mathbb R^2$ with vacuum at infinity.

For the viscous shallow water equations,
Bresch--Desjardins~\cite{BD} and
Bresch--Desjardins--Lin~\cite{BDL} derived an additional
estimate for the density gradient.
Bresch--Desjardins~\cite{BDrelation,BDapprox} extended this
estimate to more general viscosity laws satisfying the
Bresch--Desjardins (BD) relation in~\eqref{eq:bd-law}.
Mellet--Vasseur~\cite{MV} established the stability of weak
solutions by improving the integrability of the velocity.
Guo--Jiu--Xin~\cite{GJX} constructed global weak solutions
for large radial data allowing vacuum. For $\mu(\rho)=\rho$
and $\lambda(\rho)=0$, Vasseur--Yu~\cite{VY} and
Li--Xin~\cite{LX} independently proved the global existence
of weak solutions without symmetry assumptions.
Bresch--Vasseur--Yu~\cite{BVY} obtained global entropy-weak
solutions on $\mathbb T^3$ for a class of nonlinear viscosities.

For the BD viscosity law $\mu(\rho)=\rho^\alpha$,
Zhang~\cite{Zhang} obtained global strong solutions in a
three-dimensional ball with the no-slip boundary condition
for large radial data with density bounded away from zero,
provided that
\[
  \frac78\le\alpha<1,\qquad 1<\gamma<9\alpha-6.
\]
Huang--Meng--Zhang~\cite{HMZ} established the global existence
of classical solutions for $0.686<\alpha<1$ under a suitable
upper bound on $\gamma$. They also proved that vacuum disappears
in finite time for a class of weak solutions with $\alpha\ge1$.
Lei~\cite{Lei} treated both the initial-boundary value problem
in a ball and the Cauchy problem with positive far-field density for
the following range of exponents
\[
  0.67661<\alpha<1,\qquad 1<\gamma<6\alpha-3.
\]
In both settings, Lei--Liang~\cite{LL} obtained uniform upper
and positive lower bounds for the density and convergence to
equilibrium for $7-2\sqrt{10}<\alpha\le1$ and a range of
$\gamma$ including $1<\gamma\le6\alpha-3$.

In three dimensions, the condition
$\mu(\rho)+3\lambda(\rho)>0$ for $\rho>0$ requires only
$\alpha>2/3$. The stronger restriction $\alpha>7-2\sqrt{10}$
arises in the standard weighted $L^m$ estimate for the velocity
with $m>3$. In a ball, Huang--Meng~\cite{HM} removed this
restriction by estimating the positive part of the radial
velocity with a decreasing radial weight. For arbitrarily
large compatible radial data with strictly positive density,
they established the global existence and uniqueness of
classical solutions in the ranges
\[
  \begin{array}{lll}
    d=2, & \tfrac12<\alpha\le1, & \gamma>1,\\[2pt]
    d=3, & \tfrac23<\alpha\le1, & 1<\gamma\le6\alpha-3.
  \end{array}
\]
They also proved that the density remains bounded above and
away from zero uniformly in time, and that the density and
velocity converge exponentially to their equilibrium states
in $W^{1,\infty}$ and $H^2$, respectively. Their results
also cover certain non-power viscosity laws.

On a disk, Huang--Lei--Meng~\cite{HLM} allowed nonzero swirl
throughout the above two-dimensional range. For radial flows
without swirl, Li~\cite{Li} considered the viscous stress
\[
  2a\rho^\alpha D\bu+b\rho^\alpha(\divg\bu)I,\qquad a>0,
\]
and obtained global strong solutions on a disk and in the plane
for initial density bounded away from zero when
\[
  \tfrac12\le\alpha\le1,\qquad \gamma\ge1,\qquad b/a\ge-1.
\]
In a three-dimensional ball and in $\mathbb R^3$ with positive
far-field density, Li--Wu~\cite{LW} established the global
existence of strong solutions for all compatible radial $H^3$
data with density bounded away from zero when
\[
  \tfrac23\le\alpha\le1,\qquad 1\le\gamma\le6\alpha-3,\qquad
  -\frac23\le\frac ba\le\frac{2(3-2\alpha)}{3(2\alpha-1)}.
\]
For $b/a$ above this upper bound, they constructed initial data
for which vacuum forms at the center in finite time. The BD
relation $b/a=2(\alpha-1)$ falls within the global existence
range, including the endpoint $(\alpha,\gamma)=(2/3,1)$.

For $\alpha>1$, the diffusion coefficient
$\mu(\rho)/\rho=\rho^{\alpha-1}$ vanishes at infinity.
The finite-time blow-up result of Jiu--Wang--Xin~\cite{JWX}
for smooth flows of finite mass requires, in particular,
$\gamma<2\alpha-1$ and nonzero total momentum. For radial
data, the total momentum vanishes by symmetry.

For superlinear BD viscosities, Huang--Li~\cite{HLB}
studied the initial-boundary value problem in a ball under the conditions
\begin{equation}\label{eq:huang-li}
  1<\alpha<11.7,\qquad 2\alpha-1\le\gamma<3\alpha-1.
\end{equation}
They proved that a nonnegative boundary trace of the initial
radial effective velocity suffices for global existence and
constructed data with negative trace for which vacuum forms
at the boundary in finite time. In the same range of exponents,
Huang--Li~\cite{HL} established the global existence and
uniqueness of strong solutions to the Cauchy
problem~\eqref{eq:cauchy}--\eqref{eq:data} for large radial
data of finite mass with vacuum only at infinity. The density
remains bounded away from zero on each compact space-time
cylinder.

In 2022, Merle et al.~\cite{MRRS} proved that smooth solutions to the
3D isentropic compressible Navier--Stokes equations with constant
viscosity coefficients in the whole space blow up in finite time.
For the more physically realistic general compressible Navier--Stokes
equations with variable viscosity coefficients, this remains a major
challenge. An important question is whether one can characterize the
finite-time singularity and global existence of smooth solutions by
restricting the structure of the equations. In this regard, the entropy
structure introduced by Bresch and Desjardins~\cite{BDrelation,BDapprox}
plays an important role. In particular, for the 3D compressible
Navier--Stokes equations with viscosity coefficients satisfying this
relation, and $\mu=\rho^{\alpha}$, $\lambda=(\alpha-1)\rho^{\alpha}$,
a series of recent works~\cite{HLB,HL} proved that when $\alpha$ lies in the optimal
subcritical range $\frac{2}{3}<\alpha\le 1$~\cite{HM} and the
supercritical range $1<\alpha\le 11.7$ under the physical constraints, the 3D radially
symmetric compressible Navier--Stokes equations admit global smooth
solutions for arbitrarily large initial data. The goal of this paper
is to completely remove the restriction on $\alpha$ in the
supercritical regime. We prove the global well-posedness of smooth
solutions for arbitrary large radially symmetric initial data to
this equation for general $\alpha>2$. Combined with the previous
series of works, we completely resolve the global existence of
smooth solutions for radially symmetric initial data with general
optimal power-law viscosity coefficients satisfying the BD entropy
condition and the physical constraints.

\subsection{Main results}\label{subsec:statements}

All function spaces are over $\RR$ unless otherwise specified.
We write $B_R$ for the ball of radius $R$ centered at the origin
and set
\begin{equation}\label{eq:density-powers}
 a_0=\frac{\alpha-1}{2},\qquad b_0=\frac{\gamma-1}{2}.
\end{equation}

We denote the radial component of the effective velocity by $v$, so that
\begin{equation}\label{eq:effective-velocity}
 \bv=\bu+\frac{\alpha}{\alpha-1}\nabla\rho^{\alpha-1}
     =v(t,r)\frac{x}{r},\qquad
 \partial_r\rho^\alpha=\rho(v-u)\quad(r>0).
\end{equation}

\begin{definition}[Radial strong solutions]\label{def:strong}
Let $T>0$. A spherically symmetric pair $(\rho,\bu)$ is a radial
strong solution on $[0,T]$ if it satisfies~\eqref{eq:cauchy}
almost everywhere with the coefficients in~\eqref{eq:bd-law},
fulfills~\eqref{eq:data} and has the following regularity
\begin{equation}\label{eq:strong}
 \begin{cases}
 \rho\in C([0,T];L^1),\qquad
    \displaystyle\inf_{[0,T]\times B_R}\rho>0,\\[4pt]
 \rho^\sigma\in C([0,T];H^3),\qquad
 \partial_t(\rho^\sigma)\in L^\infty(0,T;H^2),\\[3pt]
 \bu\in C([0,T];H^s)\cap L^\infty(0,T;H^3),\qquad
 \bu_t\in L^\infty(0,T;H^1),\\[3pt]
 \rho^{a_0}\nabla^j\bu\in L^2(0,T;L^2),\qquad 1\le j\le4,
 \end{cases}
\end{equation}
for every $R>0$, $\sigma\in\{a_0,b_0\}$ and $5/2<s<3$.
The solution is global if these conditions hold for every $T>0$.
\end{definition}

\begin{theorem}[Global existence and uniqueness]\label{thm:global}
Assume that
\begin{equation}\label{eq:range}
 \alpha>2,\qquad 2\alpha-1\le\gamma\le6\alpha-3 .
\end{equation}
Let the initial data $(\rho_0,\bu_0)$ be spherically symmetric and
smooth near the origin. Suppose that $\rho_0(x)>0$ for all $x\in\RR$ and
\begin{equation}\label{eq:initial}
 \begin{cases}
 \rho_0\in L^1\cap L^\infty,\qquad
    \displaystyle\lim_{|x|\to\infty}\rho_0(x)=0,\qquad \bu_0\in H^3,\\
 \nabla\log\rho_0\in L^\infty,\qquad
 \nabla^2\log\rho_0,\ \nabla^3\log\rho_0\in L^2 .
 \end{cases}
\end{equation}
Then the Cauchy problem~\eqref{eq:cauchy}--\eqref{eq:data} admits a
unique global radial strong solution $(\rho,\bu)$ in the sense of
Definition~\ref{def:strong}.
The total mass is conserved. For every $T>0$ there exists a constant
$C_T\ge1$ such that
\begin{equation}\label{eq:density-bounds}
 C_T^{-1}\rho_0(r)\le\rho(t,r)\le C_T\rho_0(r),
 \qquad 0\le t\le T,\quad r\ge0 .
\end{equation}
Moreover, for all $r\ge0$, we have
\begin{equation}\label{eq:far-field}
 \sup_{0\le t\le T}
 \left(\left|\frac{\rho(t,r)}{\rho_0(r)}-1\right|
     +|u(t,r)|+|v(t,r)|+|v_r(t,r)|\right)
 \le\frac{C_T}{1+r}.
\end{equation}
\end{theorem}

\begin{remark}\label{rem:range}
For $2<\alpha<11.7$, Theorem~\ref{thm:global} extends the upper
bound on $\gamma$ in~\eqref{eq:huang-li} from $\gamma<3\alpha-1$
to $\gamma\le6\alpha-3$. It also covers all $\alpha\ge11.7$.
\end{remark}

\begin{remark}\label{rem:bounded-ball}
The global existence and uniqueness result in Theorem~\ref{thm:global}
extends to the initial-boundary value problem in a bounded ball
$B_R\subset\RR$ under the additional assumption that the initial
radial effective velocity is nonnegative on $\partial B_R$, i.e.,
$v(0,R)\ge0$. This is the same sign condition imposed by
Huang--Li~\cite{HLB}. The proof will appear in the forthcoming
paper by Fan--Huang--Lei~\cite{FHLball}.
\end{remark}

\subsection{Main ideas of the proof}\label{subsec:ideas}

Proposition~\ref{prop:local} gives local existence and uniqueness
throughout the range~\eqref{eq:range}. To extend the solution
past a finite time $T$, it suffices to bound $\rho$,
$\nabla\rho^{a_0}$ and $\nabla\bu$ in $L^\infty((0,T)\times\RR)$.
Indeed, $b_0>a_0$ and
\begin{equation}\label{eq:pressure-gradient}
 \nabla\rho^{b_0}=\frac{b_0}{a_0}\rho^{b_0-a_0}\nabla\rho^{a_0},
\end{equation}
so these bounds also control the last term in the continuation
criterion~\eqref{eq:continuation}.

\smallskip\noindent
\textit{An upper bound for the density near the origin.}
The energy and the BD entropy give $r\rho^{2\alpha-1}\le C$.
Hence a large maximum of $\rho$ can occur only near the origin.
For $0<\tau<T$, let $B=\max\{1,\sup_{[0,\tau]\times\RR}\rho\}$
as in~\eqref{eq:density-maximum}. If $B$ is large, we can choose
$b=CB^{1-2\alpha}$ so that
$\rho(t,r)\le B/2$ for $0\le t\le\tau$ and $r\ge b$.

For the Navier--Stokes--Poisson equations on a ball,
Fan--Huang--Lei~\cite{FHL} used the coupling between $u$ and $v$ to
bound the density at the center. We write
\[
 u_\pm=\max\{\pm u,0\},\qquad v_\pm=\max\{\pm v,0\}.
\]
Only $u_+$ and $v_-$ enter the upper bound for the density.
Indeed, for $0\le r<b$, integration of~\eqref{eq:effective-velocity} gives
\begin{equation}\label{eq:one-sided}
 \rho^\alpha(t,r)-\rho^\alpha(t,b)
 =\int_r^b\rho(u-v)(t,s)\dd s
 \le\int_r^b\rho(u_++v_-)(t,s)\dd s .
\end{equation}
The comparison argument of Huang--Li~\cite{HL} yields
$u_+\le CrB^{\gamma-\alpha}$ (Lemma~\ref{lem:outward}). Hence
\[
 \int_0^b\rho u_+\dd r\le CB^{\gamma-\alpha+1}b^2
 \le CB^{\gamma-5\alpha+3}.
\]
The exponent on the right is less than $\alpha$ for $\gamma<6\alpha-3$
and equals $\alpha$ at the upper endpoint.
To estimate the integral of $\rho v_-$
by the $L^m(\rho r^2\dd r)$ norm of $v_-$, H\"older's inequality
requires
\[
 \int_0^b s^{-2/(m-1)}\dd s<\infty,\qquad\text{that is,}\quad m>3 .
\]
To obtain such a moment, we test the effective velocity equation
\[
 (\partial_t+u\partial_r)v
 =\frac{\gamma}{\alpha}\rho^{\gamma-\alpha}(u-v)
\]
by $-\rho v_-^{m-1}$ with respect to $r^2\dd r$. After applying
Young's inequality, it remains to bound
\[
 \int_0^\tau\!\!\int_0^\infty
       \rho^{1+\gamma-\alpha}u_-^m r^2\dd r\dd t .
\]

\smallskip\noindent
\textit{A weighted estimate for $u_-$.}
In the usual unweighted estimate for $u_-$, the determinant
of the viscous quadratic form at $m=3$ is
\[
 D_0(3)=2\alpha(4\alpha-2)-9(\alpha-1)^2=40-(\alpha-7)^2 .
\]
The same determinant occurs in~\cite{HL} with $m=2p$. Its larger
zero, $7+2\sqrt{10}$, exceeds the upper bound $11.7$
in~\eqref{eq:huang-li}. For $\alpha\ge7+2\sqrt{10}$ the form
is indefinite for every $m>3$ (see Section~\ref{subsec:density-upper}).

For $2/3<\alpha\le7-2\sqrt{10}$ on a ball, Huang--Meng~\cite{HM} first controlled $u_-$ and $v_-$ and then tested
the momentum equation by $r^{2-\ell}u_+^{\ell-1}$, first for
$\ell=5/2$ and then for some $\ell>3$. Here we need to estimate
$u_-$. We keep the order $m=3+1/\alpha$ for $v_-$ and test the
radial momentum equation by $-r^q u_-^{n-1}$ with respect to
$r^2\dd r$, where
\[
 n=m-1=2+\frac1\alpha,\qquad
 q=\frac{(3\alpha-2)(n-2)}{2\alpha-1}\in(0,1).
\]
Since $u u_-^n=-u_-^{n+1}$, differentiating $r^q$ along the flow
produces the positive term
\[
 \frac qn\int_0^\infty\rho u_-^m r^{q+1}\dd r
\]
on the left of~\eqref{eq:weighted-balance}. This gives exactly
the order $m$ needed in the equation for $v_-$.
The viscous quadratic form is positive definite since
\[
 D_q(n)=(6\alpha-4)(n-1)
       -\big[(n-2)(\alpha-1)-q\alpha/2\big]^2>0 .
\]

To control the pressure term, we use $r^2\rho^\alpha\le C$ where
$\rho\le1$ and $r\rho^{2\alpha-1}\le C$ where $\rho>1$. With
$K=5\alpha+\gamma-3$, the choice of $q$ gives
\[
 n(\gamma-\alpha)+\alpha-(2\alpha-1)(q+n-2)-K
 =(n-1)(\gamma-6\alpha+3)\le0 .
\]
Thus the pressure remainder is bounded by $C(\rho+\rho^K)r^2$,
which is integrable by mass conservation and Lemma~\ref{lem:radial-decay}.

To use the transport term in Lemma~\ref{lem:inward-moment}, we write
\[
 \rho^{1+\gamma-\alpha}u_-^m r^2
 =\rho u_-^m r^{q+1}\big(r^{1-q}\rho^{\gamma-\alpha}\big).
\]
The same two radial bounds control the last factor by $CB^{\kappa_v}$,
where $\kappa_v=\max\{0,\gamma-\alpha-(1-q)(2\alpha-1)\}$.
Lemma~\ref{lem:effective-moment} and H\"older's inequality then give
\[
 \int_0^b\rho v_-\dd r\le C(T) B^\xi,\qquad
 m(\xi-\alpha)=\max\{-(3\alpha-2)(m-2),\,\gamma-6\alpha+3\}.
\]
For $\gamma<6\alpha-3$, both $\gamma-5\alpha+3$ and $\xi$ are
strictly less than $\alpha$. Evaluating~\eqref{eq:one-sided} at a
maximum point of $\rho$ therefore bounds $B$ independently of $\tau$.

At $\gamma=6\alpha-3$, the two estimates on shorter intervals show
that $\rho$ stays above $B/2$ on an interval of length at least
$c(T)B^{1-2\alpha}$ adjacent to a maximum point. This interval
carries a fixed positive amount of internal energy. Each fourfold
increase of the maximum therefore requires a fixed positive
contribution to the space-time integral of $\rho^\alpha d^2+\rho^K$,
where $d=\divg\bu$ and $K=2\gamma-\alpha$. The energy estimate
and Lemma~\ref{lem:radial-decay} bound the number of such increases.

\smallskip\noindent
\textit{A lower bound relative to the initial density.}
By~\eqref{eq:effective-velocity}, we have
\[
 v-u=\alpha\rho^{\alpha-2}\rho_r .
\]
For $\alpha>2$, the coefficient of $\rho_r$ vanishes at vacuum.
Integrating~\eqref{eq:effective-velocity}
controls the variation of a positive power of $\rho$, whereas
we need an upper bound on $1/\rho$ on each fixed ball. A direct
use of the continuity equation would require control of $u_r$,
which is still unavailable.

On a ball, Huang--Meng~\cite{HM} bounded the
mass of each spherical shell from below by a multiple of its
volume. Their comparison uses the divergence of
$\int_0^1\mu'(s)\dd s/s$. In the present setting, we have
\[
 \int_0^1\frac{\mu'(s)}{s}\dd s=\frac{\alpha}{\alpha-1}<\infty ,
 \qquad \inf_{\RR}\rho_0=0 .
\]
We therefore compare the density with a fixed function having
the same decay as the initial density.

We choose a positive radial weight $\omega=\omega(r)$ equal to one
near the origin and to $\rho_0$ for large $r$. Following the effective
pressure method of~\cite{BH,HL}, we set
\[
 \Theta=\frac{\omega}{\rho},\qquad
 \mathcal Y=\Theta v_r+\omega F_2(\rho),\qquad
 F_2(\rho)=\frac{\gamma}{\alpha}\int_0^\rho s^{\gamma-\alpha-2}\dd s .
\]
By~\eqref{eq:range}, we have
$\gamma-\alpha-1\ge\alpha-2>0$, so that the integral is finite
even at the lower pressure endpoint. The choice of $F_2$ cancels the term containing $u_r$ in the
equation for $\mathcal Y$. The remaining radial term is
\[
 2\frac ur(\mathcal Y-G),\qquad 0\le G\le C(T).
\]
For $\mathcal Y\ge\sup G$, it suffices to bound $u_+/r$, which
is already done in Lemma~\ref{lem:outward}. Thus we can
bound $\mathcal Y$ from above before estimating $u_-$ at the
origin. In~\eqref{eq:ratio-equation}, $\mathcal Y$ enters as an
additive term, so the maximum principle gives $\Theta\le C(T)$.

Huang--Li~\cite{HL} compared the density
along particle paths by estimating the Jacobian of the flow.
Here $\Theta=\rho_0(r)/\rho(t,r)$ for large $r$. We first
show that $\mathcal Y=O(r^{-1})$ and then compare $\Theta$
with $1\pm Ke^{Lt}/r$ in the exterior. This gives the estimate
of the density in~\eqref{eq:far-field} at the same spatial point.

\smallskip\noindent
\textit{Gradient estimates.}
Near the origin the equation for $\rho$ is now uniformly
parabolic with bounded flux $\rho\bv$. If $u_-$ had a large
maximum $N$, the rescaled momentum equation would give
$u_-\ge N/2$ on an interval of length $c/N$. Since $v$ is
bounded, \eqref{eq:effective-velocity} would force an oscillation
of $\rho^{\alpha-1}$ bounded below independently of $N$, contradicting the
interior H\"older estimate for $\rho$.

At infinity even the decay in~\eqref{eq:far-field} does not
suffice to bound $\nabla\rho^{a_0}$. Indeed, \eqref{eq:effective-velocity} gives
\begin{equation}\label{eq:gradient-target}
 |\nabla\rho^{a_0}|=\frac{a_0}{\alpha}\frac{|v-u|}{\rho^{a_0}}.
\end{equation}
To estimate the quotient
in~\eqref{eq:gradient-target} at $(t,R)$, we take
\[
 \ell=\rho_0(R)^{a_0},\qquad r=c(s)+\ell y,\qquad
 c'(s)=v(s,c(s)),\qquad c(t)=R .
\]
By~\eqref{eq:initial} and the density comparison, the rescaled
diffusion coefficient $\alpha\rho^{\alpha-1}/\ell^2$ is bounded above and
away from zero. The drift in the density equation is bounded
independently of $R$. Indeed, the mean value theorem gives
\[
 \frac{|v(s,r)-v(s,c(s))|}{\ell}
 \le |y|\,\|v_r(s)\|_\infty .
\]
At this stage we have a bound for $v_r$ by~\eqref{eq:local-gradient}.
Moving with $u$ would require the very estimate for $u_r$
that we seek. With $\rho_*=\rho_0(R)$, we have
\[
 \partial_y(\rho/\rho_*)^\alpha
   =\frac{\rho}{\rho_*}\frac{v-u}{\ell}.
\]
An interior estimate for the density equation therefore bounds
$(v-u)/\ell$. This controls the drift in the rescaled momentum
equation. Applying Lemma~\ref{lem:two-point} once more, now to
$(u-c')/\ell$, gives the bound for $u_r$.

\section{Preliminaries}\label{sec:preliminaries}

We recall the local well-posedness result for the variables
$(\rho^{a_0},\rho^{b_0},\bu)$.

\begin{proposition}[Local existence and continuation]\label{prop:local}
Let $\alpha>2$ and $\gamma\ge 2\alpha-1$. Suppose that the initial
data $(\rho_0,\bu_0)$ are spherically symmetric and satisfy
\begin{equation}\label{eq:local-data}
 \rho_0(x)>0\quad(x\in\RR),\qquad \rho_0\in L^1,\qquad
 (\rho_0^{a_0},\rho_0^{b_0},\bu_0)\in H^3 .
\end{equation}
Then the Cauchy problem~\eqref{eq:cauchy}--\eqref{eq:data} admits
a unique radial strong solution on $[0,T_0]$ for some $T_0>0$.
The time $T_0$ can be chosen in terms of $\alpha$, $\gamma$ and
an upper bound for $\|(\rho_0^{a_0},\rho_0^{b_0},\bu_0)\|_{H^3}$ alone.
If the maximal existence time $T^*$ is finite, then
\begin{equation}\label{eq:continuation}
 \int_0^{T^*}\!\left(
 \|\nabla\bu\|_\infty^2+\|\nabla\rho^{a_0}\|_\infty^2
                  +\|\nabla\rho^{b_0}\|_\infty\right)\dd t=\infty .
\end{equation}
\end{proposition}

For the continuation criterion~\eqref{eq:continuation}, we use the
a priori estimates of Wang~\cite{Wang}.

For $\sigma\in\{a_0,b_0\}$, we have $2\sigma>1$.
Thus~\eqref{eq:initial} and the chain rule give
$\rho_0^\sigma\in H^3$, so the data of Theorem~\ref{thm:global}
satisfy~\eqref{eq:local-data}.

Let $T^*$ be the maximal existence time of the solution given by
Proposition~\ref{prop:local}. Fix $0<T\le T^*$ with $T<\infty$.
We derive a priori estimates on $[0,\tau]$ for $0<\tau<T$.
The constants $C$, $C(T)$ and $C(T,R)$ may depend on the initial
data and the exponents but are independent of $\tau$. We use $C_\tau$
only to justify calculations on $[0,\tau]$.

We write the equations in radial coordinates. For $r>0$, we set
\[
 D_t=\partial_t+u\partial_r,\quad U=\frac ur,\quad V=\frac vr,\quad
 d=u_r+2U,\quad A=\alpha\rho^{\alpha-1},\quad
 F=\frac{\gamma}{\alpha}\rho^{\gamma-\alpha}.
\]
In spherical symmetry, \eqref{eq:cauchy} reduces to
\begin{equation}\label{eq:radial}
 \begin{cases}
 D_t\rho+\rho d=0,\\[2pt]
 \rho D_tu+(\rho^\gamma)_r
       =(\alpha\rho^\alpha d)_r-2U(\rho^\alpha)_r .
 \end{cases}
\end{equation}
The radial and tangential stresses are
\begin{equation}\label{eq:stress}
 \sigma_{rr}=\rho^\alpha\big(u_r+(\alpha-1)d\big),\qquad
 \sigma_{\theta\theta}=\rho^\alpha\big(U+(\alpha-1)d\big).
\end{equation}
By the BD relation, the effective velocity defined in~\eqref{eq:effective-velocity}
satisfies
\begin{equation}\label{eq:effective-transport}
 \rho D_tv+(\rho^\gamma)_r=0,\qquad D_tv=F(u-v).
\end{equation}
Substituting~\eqref{eq:effective-velocity} into the second equation
of~\eqref{eq:radial}, we obtain
\begin{equation}\label{eq:velocity}
 D_tu=A\left(u_{rr}+\frac{2u_r}{r}-\frac{2u}{r^2}\right)
 +(v-u)\big(\alpha u_r+2(\alpha-1)U-F\big).
\end{equation}
In vector form, we have
\begin{equation}\label{eq:effective-vector}
 \nabla\rho^{\alpha-1}=\frac{\alpha-1}{\alpha}(\bv-\bu),\qquad
 (\partial_t+\bu\cdot\nabla)\bv=F(\bu-\bv).
\end{equation}

These identities hold pointwise on closed annuli by Sobolev
embedding. Along the $C^1$ flow of $\bu$, \eqref{eq:effective-vector}
gives a linear ODE for $\bv$ with locally $C^1$ spatial data and
coefficients. Thus $\bv\in C([0,\tau];C^1_{\rm loc})$ and, by local
positivity, $\rho\in C([0,\tau];C^2_{\rm loc})$. At $r=0$, $u=v=0$
and $(U,V)=(u_r,v_r)$ by continuity.
Since $\bu$ is irrotational, the velocity equation has principal
part $\partial_t-A\Delta$. Local positivity and the regularity in
\eqref{eq:strong} allow interior Schauder estimates for $t>0$.

Let $w$ denote the radial component of a radial vector field
$\bw\in H^1(\RR)$. Then
\[
 \bw(x)=w(r)\frac{x}{r}\quad (r=|x|>0),\qquad
 \|rw\|_{H^1(0,\infty)}\le C\|\bw\|_{H^1(\RR)} .
\]
Applying this estimate to $\bu$ and $\bv$ and using~\eqref{eq:strong}
and~\eqref{eq:effective-velocity}, we obtain
$(ru,rv)\in C([0,\tau];H^1(0,\infty))$. Sobolev embedding therefore yields
\begin{equation}\label{eq:radial-trace}
 \lim_{R\to\infty}\ \sup_{\substack{t\le\tau\\r\ge R}}
                  r\big(|u(t,r)|+|v(t,r)|\big)=0 .
\end{equation}
\section{Upper and lower bounds for the density}\label{sec:density}
\subsection{Upper bound for the density}\label{subsec:density-upper}

We denote the total mass by $M$ and the mass inside the ball of
radius $r$ by $\mass(t,r)$. Omitting the factor $4\pi$, we set
\begin{equation}\label{eq:mass}
 M=\int_0^\infty\rho_0(r)r^2\dd r,\qquad
 \mass(t,r)=\int_0^r \rho(t,s)s^2\dd s .
\end{equation}
Let $r(t,a)$ denote the radial particle trajectory
starting from $a>0$, defined by
\[
 \begin{cases}
   r_t(t,a)=u(t,r(t,a)),\\
   r(0,a)=a.
 \end{cases}
\]
Differentiating with respect to the initial position yields
\[
 r_a(t,a)=\exp\left(
 \int_0^t u_r(s,r(s,a))\dd s
 \right)>0.
\]
Since the origin is fixed and the particle displacement
is bounded on every compact time interval, the flow
maps the half-line onto itself.

It follows from the continuity equation that
\begin{equation}\label{eq:flow}
 \rho(t,r(t,a))r^2(t,a)r_a(t,a)=\rho_0(a)a^2.
\end{equation}
Integrating~\eqref{eq:flow} with respect to the initial radius from $0$ to $a$, we obtain
\[
 \mass(t,r(t,a))=\mass(0,a).
\]
Consequently, we have
\[
 D_t\mass=0,\qquad
 \int_0^\infty\rho(t,r)r^2\dd r=M.
\]

\begin{lemma}\label{lem:energy}
For each $w\in\{u,v\}$, set
\[
 e_w=\frac12\rho w^2+\frac{\rho^\gamma}{\gamma-1},\qquad
 \cE_w(t)=\int_0^\infty e_w(t,r)r^2\dd r .
\]
For every $0\le t<T$, we have
\begin{align}
 \cE_u(t)+\int_0^t\!\!\int_0^\infty
 \rho^\alpha\big(u_r^2+2U^2+(\alpha-1)d^2\big)r^2\dd r\dd s
 &=\cE_u(0),\label{eq:energy}\\
 \cE_v(t)+\alpha\gamma\int_0^t\!\!\int_0^\infty
 \rho^{\alpha+\gamma-3}\rho_r^2 r^2\dd r\dd s
 &=\cE_v(0).\label{eq:bd-entropy}
\end{align}
\end{lemma}

\begin{proof}
The continuity equation in~\eqref{eq:radial} gives
\[
 \partial_t(r^2 e_w)+\partial_r(r^2 u e_w)
     =r^2\rho wD_tw-r^2p d .
\]
For $w=u$, we use~\eqref{eq:stress} to obtain
\begin{align*}
 r^2 u\left((\sigma_{rr})_r+\frac2r(\sigma_{rr}-\sigma_{\theta\theta})\right)
 &=\partial_r(r^2u\sigma_{rr})
     -r^2\big(\sigma_{rr}u_r+2\sigma_{\theta\theta}U\big),\\
 \sigma_{rr}u_r+2\sigma_{\theta\theta}U
 &=\rho^\alpha\big(u_r^2+2U^2+(\alpha-1)d^2\big).
\end{align*}
For $w=v$, we multiply the first equation in~\eqref{eq:effective-transport}
by $r^2v$. Using~\eqref{eq:effective-velocity}, we find
\begin{align*}
 r^2(vp_r+pd)&=\partial_r(r^2up)+r^2(v-u)p_r\\
              &=\partial_r(r^2up)
                   +\alpha\gamma r^2\rho^{\alpha+\gamma-3}\rho_r^2 .
\end{align*}
We thus obtain
\begin{align*}
 \partial_t(r^2e_u)+\partial_r\big[r^2u(e_u+p-\sigma_{rr})\big]
 &=-r^2\rho^\alpha\big(u_r^2+2U^2+(\alpha-1)d^2\big),\\
 \partial_t(r^2e_v)+\partial_r\big[r^2u(e_v+p)\big]
 &=-\alpha\gamma r^2\rho^{\alpha+\gamma-3}\rho_r^2 .
\end{align*}

Let $\chi_L(r)=\chi(r/L)$, where $\chi$ is smooth, nonincreasing,
equal to one on $[0,1]$ and zero on $[2,\infty)$. Multiply the
above identities by $\chi_L$ and integrate over $[0,t]\times(0,\infty)$,
$t\le\tau$. The boundary terms at zero vanish since $u(t,0)=0$
and $U$ is continuous there. The bounds in~\eqref{eq:strong} and
\eqref{eq:effective-velocity} give
\[
 |e_u|+|e_v|+p+|\sigma_{rr}|\le C_\tau\rho.
\]
Thus the terms containing $\chi_L'$ are bounded by
\[
 \frac{C_\tau}{L}\int_0^t\!\!\int_L^{2L}\rho r^2\dd r\dd s
       \le \frac{C_\tau t M}{L}.
\]
Since both initial energies are finite by~\eqref{eq:initial},
letting $L\to\infty$ gives~\eqref{eq:energy} and~\eqref{eq:bd-entropy}.
\end{proof}

\begin{lemma}\label{lem:radial-decay}
For $0\le t<T$ and $r>0$, we have
\begin{equation}\label{eq:radial-decay}
 r\rho^{2\alpha-1}(t,r)+r^2\rho^\alpha(t,r)\le C .
\end{equation}
Moreover, for $K=5\alpha+\gamma-3$, we have
\begin{equation}\label{eq:integrability}
 \int_0^T\!\!\int_{\RR}\rho^K\dd x\dd t\le C(T).
\end{equation}
\end{lemma}

\begin{proof}
Put $g=\rho^{\alpha-1/2}$ and $j=\alpha+\gamma-1$.
Combining~\eqref{eq:effective-velocity} with~\eqref{eq:energy}
and~\eqref{eq:bd-entropy}, we obtain
\[
 g_r=\frac{\alpha-1/2}{\alpha}\sqrt\rho\,(v-u),\qquad
 \sup_{t<T}\|\nabla g(t)\|_2^2
   +\int_0^T\|\nabla\rho^{j/2}\|_2^2\dd t\le C .
\]
To prove~\eqref{eq:radial-decay}, we first integrate $g_r$ from $r$
to infinity. The Cauchy--Schwarz inequality then gives
\[
 r\rho^{2\alpha-1}(r)=r g^2(r)
 \le r\int_r^\infty |g_s|^2s^2\dd s
          \int_r^\infty s^{-2}\dd s\le C .
\]
To estimate the second term, we use~\eqref{eq:effective-velocity} and obtain
\begin{align*}
 \rho^\alpha(r)
 &\le\int_r^\infty\rho |v-u|\dd s\\
 &\le\left(\int_r^\infty\rho s^2\dd s\right)^{1/2}
       \left(\int_r^\infty\rho(v-u)^2s^{-2}\dd s\right)^{1/2}\\
 &\le\frac{\sqrt M}{r^2}
       \left(\int_r^\infty\rho(v-u)^2s^2\dd s\right)^{1/2}
 \le Cr^{-2}.
\end{align*}
Applying H\"older's inequality and the Sobolev inequality, we find
\[
 \int_{\RR}\rho^K\dd x
 =\int_{\RR}g^4\rho^j\dd x
 \le\|g\|_6^4\|\rho^{j/2}\|_6^2
 \le C\|\nabla g\|_2^4\|\nabla\rho^{j/2}\|_2^2 .
\]
Integrating in time proves~\eqref{eq:integrability}.
\end{proof}

In view of~\eqref{eq:one-sided}, we need a moment of $v_-$ of
order strictly larger than three. For $0<\tau<T$, we set
\begin{equation}\label{eq:density-maximum}
 B=\max\left\{1,\max_{0\le t\le\tau}\|\rho(t)\|_\infty\right\},
 \qquad m=3+\frac1\alpha,\qquad k=\gamma-2\alpha+1 .
\end{equation}
In particular, $m>3$ and $k\ge0$. To estimate the source in
the equation for $v_-$, we use the transport term in the momentum
estimate with
\[
 n=m-1=2+\frac1\alpha,\qquad
 q=\frac{(3\alpha-2)(n-2)}{2\alpha-1}\in(0,1).
\]

\begin{lemma}\label{lem:inward-moment}
Under the assumptions of Theorem~\ref{thm:global}, we have
\begin{equation}\label{eq:inward-moment}
 \begin{aligned}
 &\sup_{0\le t<T}\int_0^\infty\rho u_-^n r^{q+2}\dd r
  +\int_0^T\!\!\int_0^\infty \rho u_-^m r^{q+1}\dd r\dd t\\
 &\quad+\int_0^T\!\!\int_0^\infty \rho^\alpha r^q
     \big(r^2u_-^{n-2}u_r^2+u_-^n\big)\dd r\dd t\le C(T).
 \end{aligned}
\end{equation}
\end{lemma}

\begin{proof}
We first compute the viscous quadratic form for the multiplier
\[
 r^q f,\qquad f=-u_-^{n-1}=u u_-^{n-2},
\]
allowing $n>2$ and $q$ to vary. We have
\begin{equation}\label{eq:inward-test}
 f_r=(n-1)u_-^{n-2}u_r,\qquad
 fD_tu=\frac1n D_t(u_-^n),\qquad
 u u_-^n=-u_-^{n+1}.
\end{equation}
By~\eqref{eq:stress}, the momentum equation takes the form
\begin{equation}\label{eq:inward-momentum}
 \rho r^2D_tu+r^2(\rho^\gamma)_r
 =(r^2\sigma_{rr})_r-2r\sigma_{\theta\theta}.
\end{equation}
Applying the product rule to the viscous terms gives
\begin{align*}
 &-\big[(r^2\sigma_{rr})_r-2r\sigma_{\theta\theta}\big]r^q f\\
 &\quad=-\partial_r(r^{2+q}\sigma_{rr}f)
       +r^{2+q}\sigma_{rr}f_r
       +r^{1+q}(q\sigma_{rr}+2\sigma_{\theta\theta})f .
\end{align*}
The stress components in~\eqref{eq:stress} satisfy
\[
 \begin{aligned}
 r\sigma_{rr}&=\rho^\alpha\big[\alpha r u_r+2(\alpha-1)u\big],\\
 r\sigma_{\theta\theta}&=\rho^\alpha\big[(\alpha-1)r u_r+(2\alpha-1)u\big].
 \end{aligned}
\]
Substituting these expressions and using~\eqref{eq:inward-test}, we find
\begin{equation}\label{eq:inward-viscosity}
 \begin{aligned}
 &r^{2+q}\sigma_{rr}f_r+r^{1+q}(q\sigma_{rr}+2\sigma_{\theta\theta})f\\
 &\quad=\rho^\alpha r^q u_-^{n-2}\cQ^{(q)}_{\alpha,n}(ru_r,u),
 \end{aligned}
\end{equation}
where the quadratic form is given by
\begin{equation}\label{eq:quadratic-form}
 \begin{aligned}
 \cQ^{(q)}_{\alpha,n}(X,Y)
  ={}&\alpha(n-1)X^2+\big[2n(\alpha-1)+q\alpha\big]XY\\
    &+\big[4\alpha-2+2q(\alpha-1)\big]Y^2 .
 \end{aligned}
\end{equation}
For the positive part of the velocity, replacing $f$ by $u_+^{n-1}$
gives the same quadratic form. Taking $q=2-n$ in~\eqref{eq:quadratic-form}
recovers the quadratic form obtained by Huang--Meng~\cite{HM}
for power-law viscosities. For the negative part, the transport
term changes sign, so we seek a
positive power of $r$.

Let $D_q(n)$ denote the determinant of the symmetric matrix
associated with~\eqref{eq:quadratic-form}. A direct calculation gives
\[
 D_q(n)=\alpha(n-1)\big[4\alpha-2+2q(\alpha-1)\big]
        -\left[n(\alpha-1)+\frac{q\alpha}{2}\right]^2 .
\]
At order $n=3$, this reduces to
\begin{equation}\label{eq:weight-choice}
 D_q(3)=-\frac{(q-2)^2}{4}\alpha^2+(14-q)\alpha-9 .
\end{equation}
For the unweighted multiplier, differentiation with respect to $n$ gives
\[
 \begin{aligned}
 D_0(3)&=40-(\alpha-7)^2\le0,\\
 D_0'(3)&=-2\alpha^2+10\alpha-6<0,\\
 D_0''(n)&=-2(\alpha-1)^2<0
 \end{aligned}
 \qquad\text{for }\alpha\ge7+2\sqrt{10}.
\]
Hence the unweighted form is indefinite for every $n>3$ in this range.

We now take $n=m-1$ and $q=(3\alpha-2)(n-2)/(2\alpha-1)$ as above.
Completing the square, we obtain
\begin{equation}\label{eq:determinant}
 D_q(n)=(6\alpha-4)(n-1)
       -\left[(n-2)(\alpha-1)-\frac{q\alpha}{2}\right]^2
       >6\alpha-5>0 ,
\end{equation}
since $(n-2)(\alpha-1)$ and $q\alpha/2$ both lie in $(0,1)$.
The coefficient of $X^2$ is positive, so there exists $c_\alpha>0$
such that
\begin{equation}\label{eq:inward-coercivity}
 \cQ^{(q)}_{\alpha,n}(X,Y)\ge c_\alpha(X^2+Y^2),
 \qquad (X,Y)\in\R^2 .
\end{equation}

With the cutoff $\chi_L$ from the proof of Lemma~\ref{lem:energy}, we set
\[
 \phi_L=\chi_Lr^q f,\qquad
 E_{n,L}(t)=\int_0^\infty\chi_L\rho u_-^n r^{q+2}\dd r .
\]
The continuity equation and the definition of $D_t$ give
\[
 \partial_t(\rho r^2)+\partial_r(\rho u r^2)=0,\qquad
 D_t(\chi_Lr^q)=u(\chi_L'r^q+q\chi_Lr^{q-1}).
\]
At the origin $u=O_\tau(r)$ and $\partial_r(r^qf)=O_\tau(r^{q+n-2})$,
so the boundary terms vanish. Using~\eqref{eq:inward-test} and
integrating by parts, we obtain
\begin{equation}\label{eq:inward-transport}
 \begin{aligned}
 &\int_0^\infty\rho r^2\phi_L D_tu\dd r\\
 &\quad=\frac1n E_{n,L}'(t)-\frac1n\int_0^\infty
              \rho r^2u_-^n D_t(\chi_Lr^q)\dd r\\
 &\quad=\frac1n E_{n,L}'(t)+\frac qn\int_0^\infty
         \chi_L\rho u_-^{m}r^{q+1}\dd r
        -\frac1n\int_0^\infty\chi_L'\rho u u_-^n r^{q+2}\dd r .
 \end{aligned}
\end{equation}
Thus differentiating $r^q$ along the flow gives a positive term
of order $m=n+1$. We test~\eqref{eq:inward-momentum}
with $\phi_L$ and integrate by parts. By~\eqref{eq:inward-viscosity}
and~\eqref{eq:inward-transport}, we obtain
\begin{equation}\label{eq:weighted-balance}
 \begin{aligned}
 &\frac1n E_{n,L}'(t)+\frac qn\int_0^\infty
             \chi_L\rho u_-^m r^{q+1}\dd r\\
 &\quad+\int_0^\infty\chi_L\rho^\alpha r^q u_-^{n-2}
                     \cQ^{(q)}_{\alpha,n}(ru_r,u)\dd r\\
 &=\int_0^\infty\chi_L\rho^\gamma\partial_r(r^{q+2}f)\dd r+\mathcal R_L ,
 \end{aligned}
\end{equation}
where the cutoff error is given by
\[
 \mathcal R_L=\int_L^{2L}\chi_L'r^{q+2}
       \left[(\rho^\gamma-\sigma_{rr})f+\frac1n\rho u u_-^n\right]\dd r .
\]

The initial term requires no additional moment of the density.
Indeed, \eqref{eq:initial} and~\eqref{eq:radial-trace} imply that
\[
 E_{n,L}(0)\le\|ru_0\|_\infty^q\|u_0\|_\infty^{n-q}
                     \int_0^\infty\rho_0r^2\dd r\le C .
\]
To estimate the cutoff error, we use~\eqref{eq:strong},
\eqref{eq:stress} and~\eqref{eq:radial-trace}. Since $q<1<n-1$, we have
\[
 \begin{aligned}
 |\sigma_{rr}|+\rho^\gamma&\le C_\tau\rho,\\
 r^q\big(|f|+|u|u_-^n\big)
 &\le |ru|^q\big(|u|^{n-1-q}+|u|^{n+1-q}\big)\le C_\tau
 \end{aligned}
 \qquad (r\ge1,\ 0\le t\le\tau).
\]
It follows from mass conservation that
\begin{equation}\label{eq:inward-remainder}
 |\mathcal R_L(t)|\le\frac{C_\tau}{L}\int_L^{2L}\rho r^2\dd r
       \le\frac{C_\tau M}{L},\qquad L\ge1 .
\end{equation}

It remains to estimate the pressure term in~\eqref{eq:weighted-balance}.
We set
\[
 S=(r^2u_r^2+u^2)^{1/2},\qquad
 \cD=\rho^\alpha r^q u_-^{n-2}S^2 .
\]
Since $u_-\le S$, it follows from~\eqref{eq:inward-test} that
\[
 |\partial_r(r^{q+2}f)|\le Cr^{q+1}u_-^{n-2}S
 \le Cr^{q+1}(u_-^{n-2}S^2)^{(n-1)/n}.
\]
Young's inequality then gives
\begin{equation}\label{eq:inward-young}
 \begin{aligned}
 \rho^\gamma|\partial_r(r^{q+2}f)|
 &\le C\cD^{(n-1)/n}
        \rho^{\gamma-\alpha+\alpha/n}r^{1+q/n}\\
 &\le \frac{c_\alpha}{2}\cD+
        C r^{q+n}\rho^{n(\gamma-\alpha)+\alpha}.
 \end{aligned}
\end{equation}
Set $\eta=q+n-2\in(0,2)$ and $P=n(\gamma-\alpha)+\alpha$.
To control the last term, we use~\eqref{eq:radial-decay} in the form
\[
 (r^2\rho^\alpha)^{\eta/2}\le C,\qquad
 (r\rho^{2\alpha-1})^\eta\le C .
\]
Applying the first bound where $\rho\le1$ and the second where
$\rho>1$, we obtain
\begin{equation}\label{eq:pressure-split}
 r^\eta\rho^P\le C
 \begin{cases}
 \rho^{P-\alpha\eta/2}, &\rho\le1,\\
 \rho^{P-(2\alpha-1)\eta}, &\rho>1 .
 \end{cases}
\end{equation}
With $K$ as in Lemma~\ref{lem:radial-decay}, the identity
$(2\alpha-1)q=(3\alpha-2)(n-2)$ and~\eqref{eq:range} give
\begin{equation}\label{eq:pressure-gap}
 \begin{aligned}
 P-\alpha\eta/2
 &\ge n(\alpha-1)+\alpha(1-\eta/2)>1,\\
 P-(2\alpha-1)\eta-K
 &=(n-1)(\gamma-6\alpha+3)\le0 .
 \end{aligned}
\end{equation}
Combining~\eqref{eq:pressure-split} and~\eqref{eq:pressure-gap}, we find
\[
 r^\eta\rho^P\le C(\rho+\rho^K).
\]
Substituting this bound into~\eqref{eq:inward-young} yields
\begin{equation}\label{eq:inward-pressure}
 \rho^\gamma|\partial_r(r^{q+2}f)|
 \le\frac{c_\alpha}{2}\cD+C(\rho+\rho^K)r^2 .
\end{equation}

By~\eqref{eq:inward-coercivity}, the viscous term
in~\eqref{eq:weighted-balance} absorbs the first term
on the right of~\eqref{eq:inward-pressure}.
Integrating in time and applying~\eqref{eq:inward-remainder}, we obtain
\begin{align*}
 &E_{n,L}(t)+c\int_0^t\!\!\int_0^\infty
       \chi_L\big(\rho u_-^m r^{q+1}+\cD\big)\dd r\dd s\\
 &\quad\le C+C\int_0^t\!\!\int_0^\infty(\rho+\rho^K)r^2\dd r\dd s
       +\frac{C_\tau t M}{L}\\
 &\quad\le C(T)+\frac{C_\tau t M}{L},\qquad 0\le t\le\tau,
\end{align*}
where the last inequality follows from~\eqref{eq:flow}
and~\eqref{eq:integrability}. Letting first $L\to\infty$ and
then $\tau\uparrow T$, we obtain~\eqref{eq:inward-moment}.
\end{proof}

\begin{lemma}\label{lem:effective-moment}
Let $\kappa_v=\max\{0,\gamma-\alpha-(1-q)(2\alpha-1)\}$.
For $B,m$ given by~\eqref{eq:density-maximum}, we have
\begin{equation}\label{eq:effective-moment}
 \sup_{0\le t\le\tau}\int_0^\infty\rho v_-^m r^2\dd r
 +\int_0^\tau\!\!\int_0^\infty \rho F v_-^m r^2\dd r\dd t
 \le C(T) B^{\kappa_v} .
\end{equation}
\end{lemma}

\begin{proof}
Since $0<q<1$, \eqref{eq:radial-decay} gives
\[
 r^{1-q}\rho^{\gamma-\alpha}
 \le C\begin{cases}
 \rho^{\gamma-\alpha-(1-q)\alpha/2}, &\rho\le1,\\
 \rho^{\gamma-\alpha-(1-q)(2\alpha-1)}, &\rho>1
 \end{cases}
 \le CB^{\kappa_v}.
\]
Indeed, $\gamma-\alpha-(1-q)\alpha/2\ge\alpha/2-1>0$.
We multiply the second equation in~\eqref{eq:effective-transport} by
$-\rho v_-^{m-1}r^2$. Using~\eqref{eq:flow} and Young's inequality, we obtain
\begin{align*}
 &\frac1m\frac{\mathrm d}{\mathrm dt}\int_0^\infty\rho v_-^m r^2\dd r
  +\int_0^\infty\rho Fv_-^m r^2\dd r\\
 &\qquad\le\int_0^\infty\rho F u_- v_-^{m-1} r^2\dd r\\
 &\qquad\le\frac12\int_0^\infty\rho Fv_-^m r^2\dd r
         +C B^{\kappa_v}\int_0^\infty\rho u_-^m r^{q+1}\dd r ,
\end{align*}
where we used $F r^{1-q}\le CB^{\kappa_v}$.
By~\eqref{eq:initial} and~\eqref{eq:density-maximum}, the initial moment satisfies
\[
 \int_0^\infty\rho_0(v_0)_-^m r^2\dd r
 \le M\|v_0\|_\infty^m\le C B^{\kappa_v} .
\]
Integrating in time and using~\eqref{eq:inward-moment} for the
term containing $u_-^m$ yields~\eqref{eq:effective-moment}.
\end{proof}

It remains to control $u_+$ in~\eqref{eq:one-sided}. We track the
dependence on $B$ in the comparison argument of Huang--Li~\cite{HL}.

\begin{lemma}\label{lem:outward}
For $0\le t\le\tau$ and $r>0$, we have
\begin{equation}\label{eq:outward}
 \frac{u_++v_+}{\mass^{1/3}}\le C B^{\gamma-\alpha-1/3},
 \qquad u_++v_+\le Cr B^{\gamma-\alpha}.
\end{equation}
\end{lemma}

\begin{proof}
We set
\[
 P=\frac{u}{\mass^{1/3}},\quad Z=\frac{v}{\mass^{1/3}},\quad
 \sigma=\frac{r}{\mass^{1/3}},\quad e=\frac{\rho r^3}{3\mass}.
\]
It follows from~\eqref{eq:mass} and~\eqref{eq:flow} that
\[
 D_t\mass=0,\qquad
 \frac{(\mass^{1/3})_r}{\mass^{1/3}}=\frac er,\qquad
 e_r=e\frac{\rho_r}{\rho}+\frac{3e(1-e)}r .
\]
Setting $J=\mass^{1/3}$, we have $D_tJ=0$. Differentiating $u=JP$ gives
\begin{align*}
 \frac{u_r}{J}&=P_r+\frac erP,\\
 \frac{1}{J}\left(u_{rr}+\frac{2u_r}r-\frac{2u}{r^2}\right)
  &=P_{rr}+\frac{2e+2}{r}P_r
       +\left(\frac{e_r}r+\frac{e^2+e-2}{r^2}\right)P .
\end{align*}
Substituting $u=J P$, $v=J Z$ into~\eqref{eq:velocity}
and~\eqref{eq:effective-transport}, we obtain
\begin{equation}\label{eq:normalized}
 \begin{aligned}
 D_tP={}&A\left(P_{rr}+\frac{2e+2}{r}P_r
                     -\frac{2(1-e)^2}{r^2}P\right)+\alpha(v-u)P_r\\
       &+(P-Z)\left(F-\frac{C_e P}{\sigma}\right),\\
 D_t Z={}& F(P-Z),\qquad C_e=2(\alpha-1)+(\alpha+1)e .
 \end{aligned}
\end{equation}
To simplify the zeroth-order term in the first equation, we used
\[
 \frac{e_r}r+\frac{e^2+e-2}{r^2}
 =\frac{e\rho_r}{r\rho}-\frac{2(1-e)^2}{r^2},
 \qquad A\frac{\rho_r}{\rho}=v-u .
\]
Set $y=\rho^{1/3}\sigma$. Since $y^3=3e$, we obtain
\begin{equation}\label{eq:reaction}
 \frac{F\sigma}{C_e}=\frac{\gamma}{\alpha}\rho^{\gamma-\alpha-1/3}
       \frac{y}{2(\alpha-1)+(\alpha+1)y^3/3}
 \le C B^{\gamma-\alpha-1/3}.
\end{equation}

At the origin the continuous extensions of $P$ and $Z$ are given by
\[
 \lim_{r\downarrow0}\frac{\mass(t,r)}{r^3}=\frac{\rho(t,0)}3,\qquad
 (P,Z)(t,0)=\left(\frac3{\rho(t,0)}\right)^{1/3}(u_r,v_r)(t,0).
\]
Since $\mass(0,r)\to M>0$ as $r\to\infty$, both initial values
are bounded. In view of~\eqref{eq:reaction}, we may choose
\[
 N=C B^{\gamma-\alpha-1/3}>
 \max\left\{\sup_{r>0}P(0,r),\ \sup_{r>0}Z(0,r),\
    \sup_{\substack{t\le\tau\\r>0}}\frac{F\sigma}{C_e}\right\}.
\]
Set
\begin{equation}\label{eq:center-barrier}
 b_\eps=N+\eps e^{L_\tau t}/r,\qquad
 L_\tau>1+\sup_{t\le\tau,\,r>0}(|U|+\alpha|V-U|).
\end{equation}
For fixed $\tau$ the supremum in~\eqref{eq:center-barrier} is
finite by the regularity in Section~\ref{sec:preliminaries}.
Moreover, $P,Z\to0$ uniformly on $[0,\tau]$ as $r\to\infty$ by
\eqref{eq:radial-trace} and~\eqref{eq:flow}. A first contact with
$b_\eps$ must therefore occur at $0<r<\infty$.

At a first contact with $Z$, \eqref{eq:normalized} gives
\[
 0\le D_t(Z-b_\eps)=F(P-Z)-(L_\tau-U)(b_\eps-N)<0 .
\]
At a first contact with $P$, the reaction term in~\eqref{eq:normalized}
is nonpositive by the choice of $N$. Direct differentiation gives
\[
 (b_\eps)_{rr}+\frac{2e+2}{r}(b_\eps)_r
  =-\frac{2e}{r^2}(b_\eps-N)\le0 .
\]
Thus~\eqref{eq:center-barrier} yields
\[
 0\le D_t(P-b_\eps)
 \le\big(\alpha|V-U|+U-L_\tau\big)(b_\eps-N)<0 .
\]
Letting $\eps\downarrow0$, we obtain $P,Z\le N$. It follows that
\[
 u_++v_+\le 2N\mass^{1/3}
 \le 2N(Br^3/3)^{1/3}\le CrB^{\gamma-\alpha},
\]
which proves~\eqref{eq:outward}.
\end{proof}

\begin{proposition}\label{prop:density-upper}
Under the assumptions of Theorem~\ref{thm:global}, we have
\begin{equation}\label{eq:density-upper}
 \sup_{0\le t<T}\|\rho(t)\|_\infty\le C(T).
\end{equation}
\end{proposition}

\begin{proof}
By~\eqref{eq:radial-decay}, there exists $C_0\ge1$ such that
\[
 \rho(t,r)\le C_0 r^{-1/(2\alpha-1)} .
\]
It suffices to consider $B>2C_0$. We set
\begin{equation}\label{eq:radius}
 b=(2C_0/B)^{2\alpha-1}\in(0,1).
\end{equation}
Then $\rho(t,r)\le B/2$ for $r\ge b$. For $0\le r<b$,
\eqref{eq:one-sided} yields
\begin{equation}\label{eq:two-terms}
 \rho^\alpha(t,r)\le 2^{-\alpha}B^\alpha+
       \int_0^b\rho u_+\dd s+\int_0^b\rho v_-\dd s .
\end{equation}
It follows from~\eqref{eq:outward}, \eqref{eq:radius} and~\eqref{eq:range} that
\begin{equation}\label{eq:outward-integral}
 \int_0^b\rho u_+\dd s
 \le CB^{\gamma-\alpha+1} b^2
 \le CB^{\gamma-5\alpha+3}\le CB^\alpha .
\end{equation}
On the other hand, H\"older's inequality and~\eqref{eq:effective-moment} yield
\begin{equation}\label{eq:inward-integral}
 \begin{aligned}
 \int_0^b\rho v_-\dd s
 &\le\left(\int_0^b\rho v_-^m s^2\dd s\right)^{1/m}
        \left(\int_0^b\rho s^{-2/(m-1)}\dd s\right)^{(m-1)/m}\\
 &\le C(T) B^{(\kappa_v+m-1)/m}b^{(m-3)/m}
 \le C(T)B^\xi .
 \end{aligned}
\end{equation}
In the second inequality of~\eqref{eq:inward-integral}, we used the bound
\[
 \int_0^b\rho s^{-2/(m-1)}\dd s
 \le \frac{m-1}{m-3}\, B b^{(m-3)/(m-1)} .
\]
This is where the strict inequality $m>3$ is needed.
Substituting the value of $b$ from~\eqref{eq:radius} and using
$(2\alpha-1)q=(3\alpha-2)(m-3)$, we obtain
\begin{equation}\label{eq:density-gap}
 \begin{aligned}
 \xi&=\frac{\kappa_v+m-1-(2\alpha-1)(m-3)}{m},\\
 m(\xi-\alpha)&=\kappa_v-(3\alpha-2)(m-2)\\
 &=\max\{-(3\alpha-2)(m-2),\,\gamma-6\alpha+3\}\le0 .
 \end{aligned}
\end{equation}
By~\eqref{eq:strong} and~\eqref{eq:radial-decay}, the spatial maximum
of $\rho$ is attained and depends continuously on time.
Let $\rho(t_*,r_*)=B$, where $t_*\le\tau$ and $r_*<b$.
If $\gamma<6\alpha-3$, then~\eqref{eq:two-terms}--\eqref{eq:density-gap}
give
\[
 (1-2^{-\alpha})B^\alpha
 \le C(T)\big(B^{\gamma-5\alpha+3}+B^\xi\big).
\]
Both exponents are strictly less than $\alpha$, so $B\le C(T)$.

It remains to consider $\gamma=6\alpha-3$. At time $t_*$, let
$r_*+h$ be the first radius to the right of $r_*$ at which
$\rho=B/2$. Then $0<h\le b$ and $\rho\ge B/2$ on $[r_*,r_*+h]$.
Applying~\eqref{eq:outward} and the first inequality
in~\eqref{eq:inward-integral} on this interval, we obtain
\begin{align*}
 (1-2^{-\alpha})B^\alpha
 &\le\int_{r_*}^{r_*+h}\rho(u_++v_-)\dd s\\
 &\le CB^{\gamma-\alpha+1}bh
       +C(T)B^{(\kappa_v+m-1)/m}h^{(m-3)/m}\\
 &\le C(T)B^\alpha
    \left(\frac hb+\left(\frac hb\right)^{(m-3)/m}\right).
\end{align*}
Here we used $\int_{r_*}^{r_*+h}s^{-2/(m-1)}\dd s
\le\int_0^h s^{-2/(m-1)}\dd s$ and $\xi=\alpha$ in~\eqref{eq:density-gap}.
Thus $h\ge c(T)b$. Since $\gamma=3(2\alpha-1)$, we have
\[
 \int_{r_*}^{r_*+h}\rho^\gamma(t_*,r)r^2\dd r
 \ge (B/2)^\gamma h^3/3\ge c(T)>0 .
\]

Set $B_0=\max\{2C_0,\|\rho_0\|_\infty\}$ and $t_0=0$.
For $j\ge1$, let $t_j<T$ be the first time at which
$\|\rho(t_j)\|_\infty=B_j=4^jB_0$, whenever this level is reached.
Take $\tau=t_j$ in the preceding argument and set $L=B_{j-1}$.
The quantity
\[
 J_L(t)=\int_0^\infty(\rho^\gamma-L^\gamma)_+r^2\dd r
\]
vanishes at $t_{j-1}$. At $t_j$ the interval found above has
$\rho\ge B_j/2=2L$, so $\rho^\gamma-L^\gamma\ge
(1-2^{-\gamma})\rho^\gamma$ there. Hence $J_L(t_j)\ge c(T)>0$
uniformly in $j$.
By~\eqref{eq:radial-decay} the integrand has bounded spatial support.
The continuity equation and the chain rule for the positive part
give absolute continuity of $J_L$ on $[t_{j-1},t_j]$ and, almost
everywhere,
\[
 J_L'(t)=-\int_{\rho>L}\big((\gamma-1)\rho^\gamma+L^\gamma\big)d(t,r)\,r^2\dd r .
\]
Since $2\gamma-\alpha=K$, Young's inequality yields
\begin{align*}
 c(T)&\le C\int_{t_{j-1}}^{t_j}\!\!\int_0^\infty
        \rho^\gamma|d|r^2\dd r\dd t\\
 &\le C\int_{t_{j-1}}^{t_j}\!\!\int_0^\infty
        \big(\rho^\alpha d^2+\rho^K\big)r^2\dd r\dd t .
\end{align*}
Summing over the disjoint time intervals and using~\eqref{eq:energy}
and~\eqref{eq:integrability}, we bound the number of levels reached
before $T$. This proves~\eqref{eq:density-upper}.
\end{proof}

\begin{remark}\label{rem:endpoints}
At $\gamma=2\alpha-1$ we have $\kappa_v=0$ in~\eqref{eq:effective-moment}.
At $\gamma=6\alpha-3$ both powers of $B$ in~\eqref{eq:outward-integral}
and~\eqref{eq:inward-integral} equal $\alpha$. The estimate on the
interval where $\rho\ge B/2$ allows us to include this endpoint.
\end{remark}

\subsection{Lower bound for the density and far-field behavior}\label{subsec:positivity}

To compare $\rho$ with $\rho_0$, we first estimate both velocities
away from the origin. Combining Lemma~\ref{lem:outward} and
Proposition~\ref{prop:density-upper} with the bound $\mass\le M$, we obtain
\begin{equation}\label{eq:positive-parts}
 u_++v_++U_++V_+\le C(T).
\end{equation}
To control the inward velocities and their decay at infinity, we
use the fact that the radial operator in~\eqref{eq:velocity} satisfies
\[
 \mathcal L(r^{-2})=0,\qquad
 \mathcal L=\partial_{rr}+2r^{-1}\partial_r-2r^{-2}.
\]

\begin{lemma}\label{lem:inward-comparison}
There exist constants $K_0,L>0$ depending only on $T$, the initial
data and the exponents such that the function $b=K_0e^{Lt}/r$ satisfies
\begin{equation}\label{eq:inward-comparison}
 -b-b^2\le u(t,r),\,v(t,r)\le b,\qquad 0\le t<T,\quad r>0 .
\end{equation}
\end{lemma}

\begin{proof}
The lower barrier of Huang--Li~\cite{HL} contains a term
independent of $r$. Here we use the lower barrier
\[
 w(t,r)=-b(t,r)-b(t,r)^2 .
\]
Since $\mathcal L(b^2)=0$, direct differentiation gives
\begin{equation}\label{eq:comparison-identities}
 \begin{aligned}
 D_tb&=(L-U)b, & D_tw&=-(L-U)(b+2b^2),\\
 \mathcal L b&=-2b/r^2, &\mathcal L w&=2b/r^2 .
 \end{aligned}
\end{equation}
We choose $K_0$ and $L$ so that
\[
 K_0>1+\sup_{r>0}r(|u_0|+|v_0|),\qquad L>\sup U_+ .
\]
By~\eqref{eq:radial-trace}, on $[0,\tau]$ a first contact can occur
only at a finite, positive radius. At a contact with $v$, the sign of
$D_tv=F(u-v)$ contradicts~\eqref{eq:comparison-identities} at either
barrier.

At a first contact of $u$ with the upper barrier, we have
\[
 u=b,\qquad u_r=b_r,\qquad \mathcal L u\le\mathcal L b,\qquad
 \alpha b_r+2(\alpha-1)b/r=(\alpha-2)b/r\ge0.
\]
It then follows from~\eqref{eq:velocity} that
\[
 D_tu\le F(b-v)\le F(2b+b^2)\le C(T)b ,
\]
where $b=u\le C(T)$ by~\eqref{eq:positive-parts}.
At a first contact of $u$ with the lower barrier, we have
\[
 u=w,\qquad u_r=w_r,\qquad \mathcal L u\ge\mathcal L w,\qquad
 \alpha w_r+2(\alpha-1)w/r=\frac{2b^2-(\alpha-2)b}{r}.
\]
Substituting into~\eqref{eq:velocity}, we obtain
\begin{equation}\label{eq:lower-contact}
 D_tu\ge (v-w)\left(\frac{2b^2-(\alpha-2)b}{r}-F\right).
\end{equation}
The fraction in~\eqref{eq:lower-contact} is nonnegative if
$2b\ge\alpha-2$. Otherwise, using $1/r\le b$, we find
\[
 0\le\frac{(\alpha-2)b-2b^2}{r}
      \le(\alpha-2)b^2\le\frac{(\alpha-2)^3}{4}.
\]
Since $0\le v-w\le 2b+b^2$, \eqref{eq:lower-contact} gives
\[
 D_tu\ge-C(T)(v-w)\ge-C_0(b+2b^2),
\]
where we may take the same constant $C_0$ in both contact estimates,
independently of $L$. From~\eqref{eq:comparison-identities}, we obtain
\[
 L>C_0+\sup U_+
 \quad\Longrightarrow\quad
 \begin{cases}
 D_tu\le C_0 b<D_tb &\text{at }u=b,\\
 D_tu\ge-C_0(b+2b^2)>D_tw &\text{at }u=w .
 \end{cases}
\]
This excludes both contacts.
\end{proof}

Huang--Li~\cite{HL} estimated the specific volume
$1/\rho$ on a material interval. To obtain an estimate on the whole
half-line, we introduce a common weight for the specific volume and
the effective pressure.

\begin{proposition}\label{prop:density-lower}
For $0\le t<T$ and $r\ge0$, we have
\begin{equation}\label{eq:density-lower}
 \rho(t,r)\ge c(T)\rho_0(r),\qquad
 \sup_{t<T}\|\bv(t)\|_\infty\le C(T).
\end{equation}
Moreover, $v_r(t,r)\le C(T,R)$ for $0\le r\le R$.
\end{proposition}

Choose $\zeta\in C^\infty([0,\infty))$ with $\zeta=0$ on $[0,1]$
and $\zeta=1$ on $[2,\infty)$. We define the weight by
\[
 \omega(r)=\exp\{\zeta(r)\log\rho_0(r)\}.
\]
By construction, $\omega=1$ on $[0,1]$ and $\omega=\rho_0$ on
$[2,\infty)$. Moreover, we have
\begin{equation}\label{eq:weight-profile}
 \psi=(\log\omega)_r,\qquad
 C^{-1}\rho_0\le\omega\le C\rho_0,\qquad
 |\psi|+|\psi'|\le C .
\end{equation}
Indeed, radial symmetry and~\eqref{eq:initial} imply that
$(\log\rho_0)_{rr}\in H^1(1,\infty)$ with respect to $\dd r$.
Since $\psi=0$ for $r\le1$, it follows from~\eqref{eq:inward-comparison}
and~\eqref{eq:weight-profile} that
\begin{equation}\label{eq:weight-drift}
 |u\psi|+|v\psi|\le C(T).
\end{equation}

Following~\cite{BH,HL}, we define the effective pressure $Y$ by
\begin{subequations}
\begin{equation}\label{eq:effective-pressure}
 z=\frac1\rho,\qquad
 F_2=\frac{\gamma}{\alpha(\gamma-\alpha-1)}\rho^{\gamma-\alpha-1},
 \qquad Y=zv_r+F_2.
\end{equation}
The function $F_2$ then satisfies
\begin{equation}\label{eq:pressure-primitive}
 F_2'(\rho)=\frac{F}{\rho^2},\qquad
 0\le Fz+F_2=(\gamma-\alpha)F_2\le C(T).
\end{equation}
\end{subequations}
The bound in~\eqref{eq:pressure-primitive} follows from~\eqref{eq:density-upper}
since $\gamma-\alpha-1\ge\alpha-2>0$.
To differentiate $v$ without introducing $v_{rr}$, we first integrate
\eqref{eq:effective-transport} along the particle path $r(t,a)$. This gives
\[
 v(t,r(t,a))=v_0(a)+\int_0^t [F(u-v)](s,r(s,a))\dd s .
\]
The integrand is continuously differentiable in $a$ by
Section~\ref{sec:preliminaries}. Differentiating with respect to $a$,
we obtain
\begin{align*}
 \frac{\mathrm d}{\mathrm dt}\big(v_r(t,r(t,a))r_a(t,a)\big)
   &=\big[F(u_r-v_r)+F_r(u-v)\big](t,r(t,a))r_a(t,a),\\
 \frac{\mathrm d}{\mathrm dt}r_a(t,a)&=u_r(t,r(t,a))r_a(t,a).
\end{align*}
Dividing the first equation by $r_a>0$ and using the second
together with $A\rho_r/\rho=v-u$, we find
\begin{equation}\label{eq:effective-derivative}
 \begin{aligned}
 D_tv_r&=F(u_r-v_r)-u_rv_r-Q,\\
 Q&=F_r(v-u)=\frac{\gamma(\gamma-\alpha)}{\alpha^2}
                          \rho^k(v-u)^2\ge0 .
 \end{aligned}
\end{equation}
Here and below the material derivative of $v_r$ is understood
along the flow. The formula extends to the trajectory $a=0$ by
continuity. We now define the weighted quantities
\begin{equation}\label{eq:weighted-pressure}
 \Theta=\omega z,\qquad \mathcal Y=\omega Y=\Theta v_r+\omega F_2,
 \qquad G=\omega(Fz+F_2).
\end{equation}

\begin{lemma}\label{lem:pressure-upper}
There exists a constant $C(T)>0$ such that
\[
    \sup_{0\le t<T}\sup_{r\ge 0}\mathcal Y(t,r)
    \le C(T).
\]
\end{lemma}

\begin{proof}
Since $D_tz=zd$, \eqref{eq:pressure-primitive} and~\eqref{eq:effective-derivative}
give
\begin{align*}
 D_t(zv_r)
 &=z(u_r+2U)v_r+z\big[F(u_r-v_r)-u_rv_r-Q\big]\\
 &=(2U-F)zv_r+Fzu_r-zQ,\\
 D_tF_2&=\frac{F}{\rho^2}D_t\rho=-Fz(u_r+2U).
\end{align*}
Adding the last two identities and recalling~\eqref{eq:effective-pressure},
we eliminate $u_r$ and obtain
\[
 D_tY=-FY+2U(Y-F_2-Fz)+FF_2-zQ .
\]
Multiplying by $\omega$ and using $D_t\omega=u\psi\omega$, we obtain
\begin{equation}\label{eq:exterior-pressure}
 D_t\mathcal Y
 = (u\psi-F)\mathcal Y+2U(\mathcal Y-G)
                         +\omega FF_2-\Theta Q .
\end{equation}
It follows from~\eqref{eq:pressure-primitive} and~\eqref{eq:weight-profile}
that
\[
 0\le G=(\gamma-\alpha)\omega F_2\le C(T),\qquad
 0\le\omega FF_2\le C(T).
\]
At this stage, we have only the upper bound for $U$ in
\eqref{eq:positive-parts}. This suffices because on the set
$\mathcal Y\ge\sup G$ we have
\[
 2U(\mathcal Y-G)\le 2U_+\mathcal Y,\qquad -\Theta Q\le0.
\]
Substituting these bounds into~\eqref{eq:exterior-pressure}
and using~\eqref{eq:weight-drift}, we deduce that
\[
 D_t\mathcal Y\le (|u\psi|+2U_+)\mathcal Y+\omega FF_2
      \le C(T)(1+\mathcal Y)\qquad\text{if }\mathcal Y\ge\sup G .
\]
In particular, the constant is independent of $\sup\Theta$.

It remains to estimate $\mathcal Y$ at $t=0$. For $r\ge2$, we have
\[
 v_0=u_0+\alpha\rho_0^{\alpha-1}\psi .
\]
Differentiating with respect to $r$, we obtain
\begin{equation}\label{eq:initial-slope}
 v_{0r}=u_{0r}+\alpha\rho_0^{\alpha-1}
             \big(\psi'+(\alpha-1)\psi^2\big).
\end{equation}
By~\eqref{eq:initial} and~\eqref{eq:weight-profile}, $v_{0r}$ is
bounded on $[2,\infty)$ and continuous on $[0,2]$. Hence we have
\[
 \|\mathcal Y(0)\|_\infty
 \le \|\omega/\rho_0\|_\infty\|v_{0r}\|_\infty
       +\|\omega F_2(\rho_0)\|_\infty\le C .
\]
We choose a comparison function $N$ satisfying
\[
 M_1>\max\{\sup G,\|\mathcal Y(0)\|_\infty\},\qquad
 N(t)=(1+M_1)e^{Lt}-1,\qquad L>C(T).
\]
At a first contact between $\mathcal Y$ and $N$ along a particle
path, we would have
\[
 0\le D_t(\mathcal Y-N)\le (C(T)-L)(1+N)<0 .
\]
This rules out a first contact. Consequently, we have
\begin{equation}\label{eq:pressure-upper}
 \mathcal Y(t,r)\le C(T).
\end{equation}
\end{proof}

\begin{proof}[Proof of Proposition~\ref{prop:density-lower}]
We use Lemma~\ref{lem:pressure-upper} to bound $\Theta$ from above.
By~\eqref{eq:effective-velocity}, we have
\[
 u=v+A\frac{z_r}{z},\qquad
 A_r=(\alpha-1)(v-u),\qquad A\frac{z_r}{z}=u-v .
\]
Differentiating the first identity and using the other two, we find
\begin{align*}
 zu_r&=zv_r+A z_{rr}+A_r z_r-A\frac{z_r^2}{z}\\
     &=zv_r+A z_{rr}+\alpha(v-u)z_r .
\end{align*}
Substituting this expression into $D_tz=zd$ and returning to Eulerian
coordinates, we obtain
\begin{equation}\label{eq:specific-volume}
 z_t=A z_{rr}+\beta z_r+2Uz+Y-F_2,\qquad
 \beta=\alpha(v-u)-u .
\end{equation}
Differentiating the relation $\Theta=\omega z$ in~\eqref{eq:weighted-pressure}
gives
\[
 \omega z_r=\Theta_r-\psi\Theta,\qquad
 \omega z_{rr}=\Theta_{rr}-2\psi\Theta_r+(\psi^2-\psi')\Theta .
\]
Multiplying~\eqref{eq:specific-volume} by $\omega$ and using these
identities, we obtain
\begin{equation}\label{eq:ratio-equation}
 \begin{aligned}
 \Theta_t&=A\Theta_{rr}+(\beta-2A\psi)\Theta_r
                      +c_1\Theta+\mathcal Y-\omega F_2,\\
 c_1&=2U+A(\psi^2-\psi')-\beta\psi .
 \end{aligned}
\end{equation}
Since $\psi=0$ near the origin, we obtain from~\eqref{eq:positive-parts},
\eqref{eq:weight-profile} and~\eqref{eq:weight-drift} that
\[
 c_1\le 2U_++ A(|\psi|^2+|\psi'|)
               +\alpha|v\psi|+(\alpha+1)|u\psi|\le C(T).
\]
Only this upper bound on the zeroth-order coefficient is needed.

We next check the boundary condition at infinity for a fixed $\tau<T$.
Whenever $r(t,a)\ge2$, it follows from~\eqref{eq:flow} that
\begin{equation}\label{eq:ratio-trace}
 \Theta(t,r(t,a))=\frac{\rho_0(r(t,a))}{\rho_0(a)}
 \exp\!\left(\int_0^t d(s,r(s,a))\dd s\right).
\end{equation}
For $0\le t\le\tau$, the displacement $|r(t,a)-a|$ is bounded
by $C_\tau$. For $a>2+C_\tau$ it follows from~\eqref{eq:ratio-trace}
that
\begin{align*}
 |\log\Theta(t,r(t,a))|
 &\le\|\nabla\log\rho_0\|_\infty |r(t,a)-a|
             +\int_0^t|d(s,r(s,a))|\dd s\\
 &\le C\tau\sup_{\substack{0\le s\le\tau\\r\ge a-C_\tau}}
                    \big(|u(s,r)|+|d(s,r)|\big).
\end{align*}
By~\eqref{eq:strong} and Sobolev embedding, $\bu$ and $\nabla\bu$ are continuous in time
with values in $C_0(\RR)$. The last supremum thus tends to zero
as $a\to\infty$. Since $|r(t,a)-a|\le C_\tau$, this proves that
$\Theta(t,r)\to1$ as $r\to\infty$, uniformly on $[0,\tau]$.

We choose a function $N$ satisfying
\[
 N(0)>\max\{1,\|\omega/\rho_0\|_\infty\},\qquad
 N'=C_1(1+N).
\]
By the preceding limit, a first contact of $\Theta$ with $N$ from
below can occur only at a finite radius. At such a point, we have
\[
 \Theta=N,\qquad \Theta_t\ge N',\qquad \Theta_r=0,\qquad
 \Theta_{rr}\le0 .
\]
These relations hold also at the origin by radial symmetry, with
$U(t,0)=u_r(t,0)$. Using~\eqref{eq:pressure-upper}
in~\eqref{eq:ratio-equation}, we obtain
\[
 C_1(1+N)\le\Theta_t\le C(T)(1+N),
\]
which is impossible if $C_1>C(T)$. Since $N$ is independent of
$\tau$, we conclude that
\begin{equation}\label{eq:ratio-upper}
 0<\Theta(t,r)\le C(T),\qquad 0\le t<T,\quad r\ge0 .
\end{equation}
Combining~\eqref{eq:weight-profile} and~\eqref{eq:ratio-upper}, we obtain
\[
 \rho(t,r)=\frac{\omega(r)}{\Theta(t,r)}\ge c(T)\rho_0(r).
\]
Consequently, for every $R>0$, we have
\[
 \inf_{0\le t<T,\,0\le r\le R}\rho(t,r)
       \ge c(T)\min_{0\le r\le R}\rho_0(r)>0 .
\]

Finally, \eqref{eq:density-upper} and~\eqref{eq:pressure-upper} give
\[
 v_r=\frac{\rho}{\omega}(\mathcal Y-\omega F_2)
 \le C(T,R),\qquad 0\le r\le R .
\]
Taking $R=1$ and using~\eqref{eq:inward-comparison} at $r=1$, we find
\[
 v(t,r)=v(t,1)-\int_r^1v_r(t,s)\dd s\ge-C(T),\qquad 0\le r\le1 .
\]
Together with~\eqref{eq:positive-parts} and~\eqref{eq:inward-comparison},
this proves the bound for $\bv$.
\end{proof}

In the proof of Proposition~\ref{prop:density-lower}, we used the
convergence of $\Theta$ to $1$ at infinity on each interval $[0,\tau]$.
We now derive a rate of convergence uniform in $\tau<T$.

\begin{proposition}\label{prop:exterior-density}
There exists $R_0=R_0(T)\ge2$ such that
\begin{equation}\label{eq:exterior-density}
 \left|\frac{\rho(t,r)}{\rho_0(r)}-1\right|
     +|u(t,r)|+|v(t,r)|+|v_r(t,r)|\le\frac{C(T)}r
 \quad (0\le t<T,\ r\ge R_0).
\end{equation}
\end{proposition}

\begin{proof}
We first estimate $\mathcal Y$ in the exterior region. For $r\ge2$,
we have $\rho^\alpha\le C/r^2$ by~\eqref{eq:radial-decay}. Since
$\gamma-\alpha\ge\alpha-1$ and $2(\alpha-1)/\alpha>1$,
we deduce from~\eqref{eq:inward-comparison}
and~\eqref{eq:effective-derivative} that
\begin{equation}\label{eq:decay}
 A+F\le Cr^{-2(\alpha-1)/\alpha}\le C/r,\qquad
 |u|+|v|\le C(T)/r,\qquad Q\le C(T)/r^2 .
\end{equation}
The estimate $Q\le C(T)(v-u)^2$ holds even when $k=0$.
Combining~\eqref{eq:ratio-upper} with~\eqref{eq:decay}, we obtain
\[
 |U|\le\frac{C(T)}{r^2},\qquad
 \frac{G}{\gamma-\alpha}=\omega F_2
       =\frac{\Theta F}{\gamma-\alpha-1}\le\frac{C(T)}r .
\]
Spherical symmetry and~\eqref{eq:initial} give
\[
 \|ru_{0r}\|_{H^1(1,\infty)}^2
 \le C\int_1^\infty (|u_{0r}|^2+|u_{0rr}|^2)r^2\dd r
 \le C\|\bu_0\|_{H^2}^2 .
\]
Thus $|u_{0r}|\le C/r$ for $r\ge1$ by Sobolev embedding.
Since $\Theta(0,r)=1$ for $r\ge2$, it follows from
\eqref{eq:initial-slope} and~\eqref{eq:decay} that
\[
 |\mathcal Y(0,r)|\le |u_{0r}|+C\rho_0^{\alpha-1}
                   +C F(0,r)\le C/r \qquad (r\ge2).
\]

Fix $0<t<T$ and let $r(t,a)=R$. If $R$ is sufficiently large,
then $r(s,a)\ge R/2$ for $0\le s\le t$. Indeed, otherwise
integration from the last crossing of $R/2$ up to $t$ would give
\[
 \frac R2\le T\sup_{\substack{s<T\\r\ge1}} |u(s,r)|\le C(T)
\]
by~\eqref{eq:inward-comparison}. Along this trajectory,
\eqref{eq:exterior-pressure} yields
\begin{align*}
 |D_t\mathcal Y|
 &\le (|u\psi|+F+2|U|)|\mathcal Y|
                +2|U|G+F\omega F_2+\Theta Q\\
 &\le\frac{C(T)}R|\mathcal Y|+\frac{C(T)}{R^2}.
\end{align*}
Since $a\ge R/2$, Gronwall's inequality yields
\[
 |\mathcal Y(t,R)|\le
   \left(\frac{C}{R}+\frac{C(T)t}{R^2}\right)e^{C(T)t/R}.
\]
It follows that there exists $R_*=R_*(T)\ge2$ such that
\begin{equation}\label{eq:pressure-decay}
 |\mathcal Y(t,r)|\le C(T)/r,\qquad r\ge R_* .
\end{equation}

To estimate $\Theta-1$, set
\[
 B_1=\beta-2A\psi,\qquad
 \mathcal P=\partial_t-A\partial_{rr}-B_1\partial_r .
\]
For $r\ge R_*$, we deduce from~\eqref{eq:weight-profile},
\eqref{eq:ratio-equation}, \eqref{eq:ratio-upper}
and~\eqref{eq:decay}--\eqref{eq:pressure-decay} that
\begin{equation}\label{eq:exterior-source}
 |B_1|+|c_1|\le\frac{C(T)}r,\qquad
 |\mathcal P(\Theta-1)|=|c_1\Theta+\mathcal Y-\omega F_2|
       \le\frac{C_1(T)}r .
\end{equation}
For $\eps>0$, we introduce the barrier
\[
 K_1>1+R_*\sup_{t<T}|\Theta(t,R_*)-1|,\qquad
 b_\eps(t,r)=e^{Lt}\left(\frac{K_1}r+\eps(1+r)\right).
\]
Choosing $L$ sufficiently large, independently of $\eps$, we obtain
\begin{align*}
 \mathcal P b_\eps
 &=\frac{K_1e^{Lt}}r\left(L-\frac{2A}{r^2}+\frac{B_1}r\right)
       +\eps e^{Lt}\big[L(1+r)-B_1\big]
 >\frac{C_1(T)}r .
\end{align*}
At $t=0$ and at $r=R_*$, we have $|\Theta-1|<b_\eps$.
By~\eqref{eq:ratio-upper}, the same inequality holds for all sufficiently
large $r$. Applying the comparison principle to~\eqref{eq:exterior-source}
and letting $\eps\downarrow0$, we obtain
\begin{equation}\label{eq:ratio-decay}
 |\Theta(t,r)-1|\le \frac{C(T)}r,\qquad 0\le t<T,\quad r\ge R_* .
\end{equation}
Choose $R_0\ge R_*$ so large that $\Theta\ge1/2$ for $r\ge R_0$.
Since $\omega=\rho_0$ there, we have
\[
 \left|\frac{\rho}{\rho_0}-1\right|
 =\frac{|1-\Theta|}{\Theta}\le\frac{C(T)}r,\qquad
 |v_r|=\frac{|\mathcal Y-\omega F_2|}{\Theta}\le\frac{C(T)}r .
\]
Together with~\eqref{eq:decay}, this proves~\eqref{eq:exterior-density}.
\end{proof}

Combining Propositions~\ref{prop:density-upper}, \ref{prop:density-lower}
and~\ref{prop:exterior-density}, we obtain
\begin{equation}\label{eq:density-comparison}
 C(T)^{-1}\rho_0(r)\le \rho(t,r)\le C(T)\rho_0(r)
 \qquad (0\le t<T,\ r\ge0).
\end{equation}
Indeed, the upper bound follows from~\eqref{eq:exterior-density} for
$r\ge R_0$ and from~\eqref{eq:density-upper} and
$\min_{[0,R_0]}\rho_0>0$ for $r\le R_0$.

\section{Gradient estimates and proof of the main theorem}\label{sec:regularity}

\subsection{Gradient estimates near the origin}\label{subsec:origin}

By~\eqref{eq:density-comparison}, $A$ is bounded above and away from
zero on each fixed ball, uniformly for $t<T$. We use the following
one-dimensional estimate near the origin and, after rescaling, at infinity.
The two-point argument of Andrews--Clutterbuck~\cite{AC} gives a
constant independent of the moduli of continuity of the coefficients.

\begin{lemma}\label{lem:two-point}
For $\delta>0$, set $Q_\delta=[-\delta,0]\times[-2,2]$.
Let $w=w(s,y)\in C(Q_\delta)$ be a classical solution of
\[
 w_s=a\,w_{yy}+b\,w_y+f
\]
on $(-\delta,0]\times(-2,2)$. Assume that
\[
 0<\nu\le a\le\Lambda,\qquad |b|+|f|\le\Lambda,\qquad
 |w|\le M_0,\qquad M_0\ge1 .
\]
Then we have
\begin{equation}\label{eq:two-point}
 |w(0,y)-w(0,0)|\le C M_0|y|\quad (|y|\le1),\qquad
 |w_y(0,0)|\le C M_0 ,
\end{equation}
where $C$ depends only on $\nu,\Lambda,\delta$.
\end{lemma}

\begin{proof}
In this proof, let $\omega(z)=3M_0(1-e^{-Lz})$ for $z\ge0$.
Consider the maximum of
\[
 w(s,x)-w(s,y)-\omega(|x-y|)
       -M_0(x^2+y^2-3s/\delta)
\]
on $[-\delta,0]\times[-2,2]^2$. Suppose that this maximum is
positive and is attained at $(s,x,y)$. Since $|w|\le M_0$, we have
\[
 -\delta<s\le0,\qquad |x|,|y|<2,\qquad z:=|x-y|>0 .
\]
The definition of $\omega$ then gives
\[
 \omega(z)<2M_0,\qquad e^{-Lz}>\tfrac13,\qquad
 \omega''(z)=-3M_0 L^2 e^{-Lz}<-M_0L^2 .
\]
The first derivative conditions at the maximum give
\begin{align*}
 w_y(s,x)&=\operatorname{sgn}(x-y)\omega'(z)+2M_0x,\\
 w_y(s,y)&=\operatorname{sgn}(x-y)\omega'(z)-2M_0y.
\end{align*}
Combining these identities with the second derivative conditions
in $x$ and $y$ separately, we obtain
\begin{align*}
 |w_y(s,x)|,\ |w_y(s,y)|&\le M_0(3L+4),\\
 w_{yy}(s,x),\ -w_{yy}(s,y)&\le M_0(2-L^2).
\end{align*}
At the maximum, the time derivative is nonnegative, with the
derivative taken from the left if $s=0$. Using the equation for
$w$, we find
\begin{align*}
 0&\le w_s(s,x)-w_s(s,y)+3M_0/\delta\\
  &\le M_0\big[-2\nu L^2+4\Lambda+2\Lambda(3L+4)+2\Lambda+3/\delta\big].
\end{align*}
For $L=L(\nu,\Lambda,\delta)$ sufficiently large, the right-hand side
is negative. The maximum is therefore nonpositive. Evaluating at
$(0,y,0)$ and $(0,0,y)$, we obtain
\[
 |w(0,y)-w(0,0)|\le\omega(|y|)+M_0y^2
      \le (3L+1)M_0 |y|,\qquad |y|\le1 .
\]
Dividing by $|y|$ and letting $y\to0$ proves~\eqref{eq:two-point}.
\end{proof}

In view of~\eqref{eq:positive-parts}, Lemma~\ref{lem:inward-comparison}
and Proposition~\ref{prop:density-lower}, it remains to bound $u_-$
near the origin. Using the notation of~\eqref{eq:specific-volume},
we rewrite~\eqref{eq:velocity} as
\begin{equation}\label{eq:scalar-velocity}
 \begin{aligned}
 u_t&=A(u_{rr}+2u_r/r-2u/r^2)+\beta u_r+\lambda_1 u/r+g,\\
 \beta&=\alpha(v-u)-u,\qquad \lambda_1=2(\alpha-1)(v-u),\qquad
 g=-F(v-u).
 \end{aligned}
\end{equation}
Let $t_0=\frac14\min\{T,T_0\}$, where $T_0$ is given by
Proposition~\ref{prop:local}.

\begin{lemma}\label{lem:velocity-bound}
There exists a constant $C(T)$ such that
\begin{equation}\label{eq:velocities}
 \sup_{0\le t<T}\big(\|\bu(t)\|_\infty+\|\bv(t)\|_\infty\big)\le C(T).
\end{equation}
\end{lemma}

\begin{proof}
Substituting $\rho\bu=\rho\bv-\nabla\rho^\alpha$ in the continuity
equation gives
\begin{equation}\label{eq:density-equation}
 \rho_t-\divg(A\nabla\rho)=-\divg(\rho\bv).
\end{equation}
On $B_3$, Propositions~\ref{prop:density-upper}
and~\ref{prop:density-lower} give
\[
 0<\nu\le A\le C(T),\qquad |\rho\bv|\le C(T).
\]
Thus the flux is bounded independently of $u_-$. For $t_0\le t<T$
and $x\in B_2$, the backward cylinder of radius
$\min\{1,\sqrt{t_0}\}/2$ lies in $(0,T)\times B_3$. Applying the
interior H\"older estimate~\cite{LSU}
to~\eqref{eq:density-equation}, we find that for some $\theta>0$
\begin{equation}\label{eq:density-modulus}
 \sup_{t_0\le t<T}[\rho^{\alpha-1}(t)]_{C^\theta(B_2)}\le C(T).
\end{equation}

Suppose that the maximum $N$ of $u_-$ on $[0,\tau]\times[0,2]$ is large.
By~\eqref{eq:inward-comparison} and local existence, this maximum is
attained at a point $(t_*,r_*)\in(2t_0,\tau]\times(0,1)$.
At this point we have
\[
 u=-N,\qquad u_t\le0,\qquad u_r=0,\qquad u_{rr}\ge0 ,
\]
where $u_t$ denotes the left derivative if $t_*=\tau$.
Evaluating~\eqref{eq:scalar-velocity} at this point gives
\begin{align*}
 0\ge u_t
 &=Au_{rr}+\frac{2AN}{r_*^2}
        -(v+N)\left(\frac{2(\alpha-1)N}{r_*}+F\right)\\
 &\ge\frac{2\nu N}{r_*^2}
        -(N+C(T))\left(\frac{2(\alpha-1)N}{r_*}+C(T)\right).
\end{align*}
Since $N\ge1$ and $r_*<1$, multiplication by $r_*^2/N$ yields
\[
 2\nu\le C(T)(Nr_*+r_*^2)\le C(T)Nr_*,
 \qquad Nr_*\ge c_0>0 .
\]

To estimate the length of an interval on which $u\le-N/2$, we
introduce the rescaled velocity $w$ by setting
\[
 \ell=\frac{c_0}{4N},\quad t=t_*+\ell^2s,\quad r=r_*+\ell y,\quad
 w(s,y)=\frac{u(t,r)}{N},\qquad (s,y)\in Q_1 .
\]
For large $N$, we have $t\ge t_0$ and $2\ell\le r\le2$.
By the definition of $N$ and~\eqref{eq:positive-parts},
we also have $|w|\le1$. In these variables,
\eqref{eq:scalar-velocity} becomes
\begin{equation}\label{eq:peak-scale}
 w_s=Aw_{yy}+\ell(2A/r+\beta)w_y
     +\frac{\ell^2}{N}\left(-\frac{2Au}{r^2}
                           +\frac{\lambda_1 u}{r}+g\right).
\end{equation}
The coefficients in~\eqref{eq:peak-scale} satisfy
\begin{gather*}
 |\beta|+|\lambda_1|+|g|\le C(T)N,\qquad
 \frac\ell r\le\frac12,\qquad \ell N=\frac{c_0}4 ,\\*[2pt]
 \begin{aligned}
 \ell\left|\frac{2A}r+\beta\right|
 &\le C(T)\left(\frac\ell r+\ell N\right)\le C(T),\\
 \frac{\ell^2}{N}\left|-\frac{2Au}{r^2}+\frac{\lambda_1 u}{r}+g\right|
 &\le C(T)\left(\frac{\ell^2}{r^2}+\frac{\ell^2 N}r+\ell^2\right)
 \le C(T).
 \end{aligned}
\end{gather*}
Since $w(0,0)=-1$, Lemma~\ref{lem:two-point} allows us to choose
$\eta\in(0,1)$ independently of $N$ so that
\[
 w(0,y)\le -1+C(T)|y|\le-\tfrac12,\qquad 0\le y\le\eta .
\]
For $N\ge4\|\bv(t_*)\|_\infty$, it follows that
\[
 (v-u)(t_*,r)\ge\frac N2-\|\bv(t_*)\|_\infty\ge\frac N4,
 \qquad r_*\le r\le r_*+\eta\ell .
\]
Integrating~\eqref{eq:effective-vector} gives
\[
 \rho^{\alpha-1}(t_*,r_*+\eta\ell)-\rho^{\alpha-1}(t_*,r_*)
 =\frac{\alpha-1}{\alpha}\int_{r_*}^{r_*+\eta\ell}(v-u)(t_*,r)\dd r
 \ge c N\eta\ell .
\]
Combining this inequality with~\eqref{eq:density-modulus} yields
\[
 0<\frac{c\eta c_0}{4}\le C(T)\left(\frac{\eta c_0}{4N}\right)^\theta .
\]
This bounds $N$ independently of $\tau$ and proves~\eqref{eq:velocities}.
\end{proof}

\begin{proposition}\label{prop:local-gradient}
For every $R>0$, there exists a constant $C(T,R)$ such that
\begin{equation}\label{eq:local-gradient}
 \sup_{t<T}\big(\|\nabla\bu(t)\|_{L^\infty(B_R)}
                +\|\nabla\bv(t)\|_\infty\big)\le C(T,R).
\end{equation}
\end{proposition}

\begin{proof}
\step{1} We write~\eqref{eq:scalar-velocity} as $\mathcal L_1u=g$,
where the operators are given by
\[
 \mathcal L_1=\partial_t-A\mathcal L-\beta\partial_r-\lambda_1/r,
 \qquad \mathcal L=\partial_{rr}+2r^{-1}\partial_r-2r^{-2}.
\]
We set
\[
 W=K_0(r-\kappa r^2)+\eps,\qquad
 0<r_0\le\min\{1,(2\kappa)^{-1}\},\qquad
 \nu=\inf_{[0,T)\times B_1}A>0 .
\]
For $0<r\le r_0$, we have
\[
 \mathcal L(r-\kappa r^2)=-4\kappa,\qquad
 r-\kappa r^2\ge r/2 .
\]
It follows that
\[
 \mathcal L_1 W
 \ge K_0(4\nu\kappa-|\beta|-|\lambda_1|)
             +\eps(2\nu/r^2-|\lambda_1|/r).
\]
By Lemma~\ref{lem:velocity-bound}, we can first choose $\kappa$ large
and then $r_0$ small so that $\mathcal L_1 W\ge K_0$. Since $u_0(0)=0$,
we can fix $K_0$ independently of $\eps$ so that
\[
 \begin{aligned}
 \mathcal L_1W&>|g| &&(0<t<T,\ 0<r<r_0),\\
 W&>|u| &&(t=0\ \text{or}\ r\in\{0,r_0\}).
 \end{aligned}
\]
At a first interior contact of $\pm u$ with $W$, we would have
\[
 0\le\mathcal L_1(\pm u-W)=\pm g-\mathcal L_1W<0 .
\]
Letting $\eps\downarrow0$ and using~\eqref{eq:velocities}
for $r\ge r_0$, we obtain
\begin{equation}\label{eq:angular-bound}
 \sup_{t<T,\,r>0}|U(t,r)|\le C(T).
\end{equation}

\step{2} Fix $2t_0\le t_*<T$ and $0<r_*\le R$.
On $Q_1$, we rescale the velocity by setting
\[
 \ell=\min\{r_*/4,\sqrt{t_0},1\},\quad t=t_*+\ell^2s,\quad
 r=r_*+\ell y,\quad w(s,y)=\frac{u(t,r)}{\ell}.
\]
Now $2\ell\le r\le C(T,R)\ell$, so~\eqref{eq:angular-bound} gives
$|w|\le C(T,R)$. In this case~\eqref{eq:scalar-velocity} becomes
\[
 w_s=Aw_{yy}+\ell\left(\frac{2A}r+\beta\right)w_y
              -2A\frac\ell r U+\ell\lambda_1U+\ell g .
\]
Since $\ell/r\le1/2$, the bounds~\eqref{eq:velocities}
and~\eqref{eq:angular-bound} control the drift and the last three
terms. Moreover, \eqref{eq:density-lower} gives a positive lower
bound for $A$ on $B_{R+2}$. Lemma~\ref{lem:two-point} therefore yields
\[
 |u_r(t_*,r_*)|=|w_y(0,0)|\le C(T,R).
\]
This holds at zero by continuity and on $[0,2t_0]$ by local existence.
Together with~\eqref{eq:angular-bound}, it gives the estimate of
$\nabla\bu$ on $B_R$.

\step{3} By~\eqref{eq:effective-derivative} and~\eqref{eq:velocities},
$Q$ is bounded on the whole space. Using this bound together
with~\eqref{eq:angular-bound} and~\eqref{eq:ratio-upper}
in~\eqref{eq:exterior-pressure}, we obtain
\[
 |D_t\mathcal Y|\le C(T)(1+|\mathcal Y|).
\]
Integration along the flow gives $|\mathcal Y|\le C(T)$.
By~\eqref{eq:ratio-decay}, we have $\Theta\ge1/2$ for sufficiently
large $r$. On the remaining ball, \eqref{eq:density-upper} gives
\[
 \Theta=\frac{\omega}{\rho}\ge\frac{\min\omega}{\sup\rho}>0,
\]
where the minimum is taken over that ball. It follows that
\[
 |v_r|=\frac{|\mathcal Y-\omega F_2|}{\Theta}\le C(T),\qquad
 |V|=\left|\frac1r\int_0^r v_r(t,s)\dd s\right|\le C(T) .
\]
This proves~\eqref{eq:local-gradient}.
\end{proof}

\subsection{Gradient estimates at infinity}\label{subsec:exterior-gradient}

Huang--Li~\cite{HL} estimated the Jacobian of
the particle map in terms of the initial radius. By~\eqref{eq:exterior-density},
$A(t,R)$ is comparable to $\rho_0(R)^{\alpha-1}$ for large $R$.
We use their spatial scale on intervals moving with
$v$, whose derivative is bounded by Proposition~\ref{prop:local-gradient}.

\begin{proposition}\label{prop:exterior-gradient}
There exists $R_2>0$ such that
\begin{equation}\label{eq:exterior-gradient}
 \sup_{\substack{2t_0\le t<T\\ r\ge R_2}}
 \left(\frac{|v(t,r)-u(t,r)|}{\rho_0(r)^{a_0}}+|u_r(t,r)|\right)
 \le C(T).
\end{equation}
\end{proposition}

To prove Proposition~\ref{prop:exterior-gradient}, we fix
$t_0\le t<T$ and take $R$ sufficiently large. Let $c$ solve
\begin{equation}\label{eq:moving-center}
 c'(s)=v(s,c(s))=:v_c(s),\qquad c(t)=R,\qquad t-t_0\le s\le t .
\end{equation}
This trajectory is well defined by~\eqref{eq:velocities} and
\eqref{eq:local-gradient}. We set
\[
 \rho_*=\rho_0(R),\quad \ell=\rho_*^{a_0},\quad
 r=c(s)+\ell y,\qquad t-t_0\le s\le t,\quad |y|\le2 .
\]
By~\eqref{eq:initial} and~\eqref{eq:ratio-decay}, we may increase
$R_0$ so that
\[
 \rho_0(r)\le1,\qquad \frac12\le\frac{\rho(t,r)}{\rho_0(r)}\le2,
 \qquad r\ge R_0 .
\]
We set
\[
 D_T=t_0\sup_{s<T}\|\bv(s)\|_\infty+2,\qquad R_1=R_0+D_T .
\]
If $R\ge R_1$, then $\ell\le1$. Using~\eqref{eq:moving-center}
and~\eqref{eq:initial}, we obtain
\begin{align*}
 |r-R|&\le\int_s^t|v(\sigma,c(\sigma))|\dd\sigma+2\ell
          \le D_T,\qquad r\ge R_0,\\
 \left|\log\frac{\rho_0(r)}{\rho_*}\right|
 &\le\|\nabla\log\rho_0\|_\infty |r-R|\le C(T).
\end{align*}
Since $\ell^2=\rho_*^{\alpha-1}$, it follows that
\begin{equation}\label{eq:scale}
 \frac{\rho_0(r)}{\rho_*},\ \frac{\rho(s,r)}{\rho_*}
     \in[C^{-1},C],\qquad
 0<\nu\le\frac{A(s,r)}{\ell^2}
         =\alpha\left(\frac{\rho(s,r)}{\rho_*}\right)^{\alpha-1}\le\Lambda ,
\end{equation}
where the constants are independent of $t$ and $R$.

\begin{lemma}\label{lem:moving-density}
Let $R\ge R_1$ and $t_0\le t<T$. Define
\[
 W(s,y)=\left(\frac{\rho(s,c(s)+\ell y)}{\rho_*}\right)^\alpha .
\]
Then we have
\[
 |W_y(t,0)|\le C(T).
\]
\end{lemma}

\begin{proof}
The radial form of~\eqref{eq:density-equation} is
\[
 (\partial_s+v\partial_r)\rho
 =(\rho^\alpha)_{rr}+\frac2r(\rho^\alpha)_r-\rho(v_r+2V).
\]
Applying the chain rule along the trajectory~\eqref{eq:moving-center},
we find
\begin{align*}
 \rho_*^\alpha W_s
   &=A(\partial_s+v\partial_r)\rho+(v_c-v)(\rho^\alpha)_r,\\
 \rho_*^\alpha W_y
   &=\ell(\rho^\alpha)_r,\qquad
 \rho_*^\alpha W_{yy}=\ell^2(\rho^\alpha)_{rr}.
\end{align*}
Substituting the radial equation into the expression for $W_s$ yields
\begin{equation}\label{eq:scaled-density}
 W_s=\frac{A}{\ell^2}W_{yy}
       +\left(\frac{2A}{r\ell}+\frac{v_c-v}{\ell}\right)W_y
       -\alpha\left(v_r+\frac{2v}{r}\right)W .
\end{equation}
To estimate the drift and the source term, we use
\eqref{eq:local-gradient} and~\eqref{eq:scale} to obtain
\begin{align*}
 \frac{|v(s,r)-v_c(s)|}{\ell}
  &=\left|\int_0^y v_r(s,c(s)+\ell z)\dd z\right|
      \le 2\|v_r(s)\|_\infty\le C(T),\\
 \frac{2A}{r\ell}&\le\frac{2\Lambda\ell}{r}\le C(T),\qquad
 \left|\left(v_r+\frac{2v}r\right)W\right|\le C(T).
\end{align*}
In particular, no estimate of $u_r$ enters the drift bound.
After a time translation, Lemma~\ref{lem:two-point} applied to
\eqref{eq:scaled-density} with $\delta=t_0$ gives $|W_y(t,0)|\le C(T)$.
\end{proof}

\begin{proof}[Proof of Proposition~\ref{prop:exterior-gradient}]
Using~\eqref{eq:effective-velocity} and $\ell^2=\rho_*^{\alpha-1}$,
we compute
\[
 W_y=\frac{\ell}{\rho_*^\alpha}(\rho^\alpha)_r
    =\frac{\rho}{\rho_*}\frac{v-u}{\ell}.
\]
At $(s,y)=(t,0)$ the radius is $R$. Since $t\ge t_0$ and
$R\ge R_1$ were arbitrary, Lemma~\ref{lem:moving-density}
and~\eqref{eq:scale} yield
\begin{equation}\label{eq:velocity-difference}
 |v(t,r)-u(t,r)|\le C(T)\rho_0(r)^{a_0}
 \quad(t_0\le t<T,\ r\ge R_1).
\end{equation}

We now take $2t_0\le t<T$ and $R\ge R_2=R_1+D_T$ in
\eqref{eq:moving-center}. For $t-t_0\le s\le t$ and $|y|\le2$,
we have $s\ge t_0$ and $r\ge R_1$. Applying
\eqref{eq:velocity-difference} at $(s,r)$ and using~\eqref{eq:scale},
we obtain
\[
 |v(s,r)-u(s,r)|\le C(T)\rho_0(r)^{a_0}
                   \le C(T)\rho_*^{a_0}=C(T)\ell .
\]
Combining this bound with the estimate for $v-v_c$
in the proof of Lemma~\ref{lem:moving-density} gives
\begin{equation}\label{eq:scaled-drift}
 |u-v|+|v-v_c|+|u-v_c|\le C(T)\ell .
\end{equation}
Since $c'=v_c$, it follows from~\eqref{eq:effective-transport} that
\begin{align*}
 v_c'(s)&=\big[D_tv+(v-u)v_r\big](s,c(s))\\
        &=\big[(v-u)(v_r-F)\big](s,c(s)).
\end{align*}
Hence $|v_c'|\le C(T)\ell$ by~\eqref{eq:local-gradient}
and~\eqref{eq:scaled-drift}.

Define the rescaled velocity by
\[
 \mathcal U(s,y)=\frac{u(s,r)-v_c(s)}{\ell}.
\]
The chain rule gives
\[
 \ell\mathcal U_s=u_s+v_c u_r-v_c',\qquad
 \mathcal U_y=u_r,\qquad \mathcal U_{yy}=\ell u_{rr}.
\]
In view of~\eqref{eq:scalar-velocity}, $\mathcal U$ satisfies
\begin{equation}\label{eq:scaled-velocity}
 \begin{aligned}
 \mathcal U_s={}&\frac A{\ell^2}\mathcal U_{yy}
   +\left(\frac{v_c+\beta}{\ell}+\frac{2A}{r\ell}\right)\mathcal U_y\\
 &+\frac{v-u}{\ell}\big(2(\alpha-1)U-F\big)
       -\frac{2Au}{r^2\ell}-\frac{v_c'}{\ell}.
 \end{aligned}
\end{equation}
We have $|\mathcal U|\le C(T)$ by~\eqref{eq:scaled-drift}.
For the drift and the source term in~\eqref{eq:scaled-velocity},
we use
\begin{align*}
 \frac{|v_c+\beta|}{\ell}
 &\le \frac{|v_c-u|+\alpha|v-u|}{\ell}\le C(T),\\
 \frac{|v-u|}{\ell}\big(2(\alpha-1)|U|+F\big)
       +\frac{2A|u|}{r^2\ell}+\frac{|v_c'|}{\ell}
 &\le C(T)\left(1+\frac{\ell |u|}{r^2}\right)\le C(T).
\end{align*}
In view of~\eqref{eq:scale}, we can apply Lemma~\ref{lem:two-point}
once more to obtain
\[
 |u_r(t,R)|=|\mathcal U_y(t,0)|\le C(T).
\]
Together with~\eqref{eq:velocity-difference}, this proves
\eqref{eq:exterior-gradient}.
\end{proof}

\subsection{Proof of the main theorem}\label{subsec:proof-main}

\begin{proof}[Proof of Theorem~\ref{thm:global}]
Suppose that $T^*<\infty$ and set $T=T^*$. On $B_{R_2}$, \eqref{eq:gradient-target},
\eqref{eq:density-lower} and~\eqref{eq:velocities} give a uniform
bound for $|\nabla\rho^{a_0}|$. For $2t_0\le t<T$ and $r\ge R_2$,
we use~\eqref{eq:density-lower} and~\eqref{eq:exterior-gradient}
to obtain
\[
 \frac{|v-u|}{\rho^{a_0}}
 =\left(\frac{\rho_0}{\rho}\right)^{a_0}
           \frac{|v-u|}{\rho_0^{a_0}}\le C(T).
\]
Since $|\nabla\bu|^2=u_r^2+2U^2$, we can combine~\eqref{eq:local-gradient}
on $B_{R_2}$ with~\eqref{eq:angular-bound} and~\eqref{eq:exterior-gradient}
on its complement to obtain
\[
 \|\nabla\bu(t)\|_\infty\le C(T),\qquad 2t_0\le t<T .
\]
Combining these estimates with~\eqref{eq:density-upper},
\eqref{eq:pressure-gradient} and the local bounds on $[0,2t_0]$, we obtain
\[
 \sup_{0\le t<T^*}\big(\|\nabla\bu(t)\|_\infty
      +\|\nabla\rho^{a_0}(t)\|_\infty
      +\|\nabla\rho^{b_0}(t)\|_\infty\big)<\infty .
\]
Since $T^*<\infty$, this contradicts~\eqref{eq:continuation}
in Proposition~\ref{prop:local}. Hence $T^*=\infty$.

Finally, fix $T>0$ and apply the estimates on $[0,T+1)$.
The comparison~\eqref{eq:density-comparison} gives~\eqref{eq:density-bounds}.
For $r\ge R_0$, \eqref{eq:far-field} follows from~\eqref{eq:exterior-density}.
On $B_{R_0}$ it follows from~\eqref{eq:density-comparison},
\eqref{eq:velocities} and~\eqref{eq:local-gradient}.
The mass is conserved by~\eqref{eq:flow}.
Uniqueness in the class of Definition~\ref{def:strong} follows
from Proposition~\ref{prop:local} on successive time intervals.
\end{proof}

\begin{samepage}
\section*{Acknowledgments}
\addcontentsline{toc}{section}{Acknowledgments}

X.~Huang is partially supported by the Chinese Academy of Sciences
Project for Young Scientists in Basic Research (Grant No.~\mbox{YSBR-031})
and the National Natural Science Foundation of China
(Grant No.~12494542).

\subsection*{AI assistance}

The authors acknowledge the use of AI to explore proof strategies,
check calculations, and polish the manuscript. In particular, AI
helped derive the weighted estimate for the negative part of the
radial velocity in Lemma~\ref{lem:inward-moment} and develop the
comparison argument used to establish the lower bound for the
density in Proposition~\ref{prop:density-lower}. The authors take
full responsibility for the mathematical arguments and the final
manuscript.

\vspace{0.3cm}

\noindent\textbf{Data availability statement.} Data sharing is not applicable to this article.

\vspace{0.3cm}

\noindent\textbf{Conflict of interest.} The authors declare that they have no conflict of interest.
\end{samepage}

\begingroup
\small
\phantomsection

\endgroup
\end{document}